\documentclass[11pt,a4paper]{article}
\usepackage[T1]{fontenc}
\usepackage[utf8]{inputenc}
\usepackage{lmodern}
\usepackage[margin=27mm]{geometry}
\usepackage{amsmath,amssymb,amsthm,mathtools}
\usepackage{microtype,enumitem}
\usepackage{tikz-cd}
\usepackage{xcolor}
\definecolor{ink}{HTML}{173E56}
\usepackage[colorlinks=true,linkcolor=ink,citecolor=ink,urlcolor=ink]{hyperref}
\setlist{leftmargin=*,itemsep=3pt,topsep=4pt}
\theoremstyle{plain}
\newtheorem{theorem}{Theorem}[section]
\newtheorem{proposition}[theorem]{Proposition}
\newtheorem{lemma}[theorem]{Lemma}
\newtheorem{corollary}[theorem]{Corollary}
\theoremstyle{definition}
\newtheorem{definition}[theorem]{Definition}
\newtheorem{example}[theorem]{Example}
\theoremstyle{remark}
\newtheorem{remark}[theorem]{Remark}

\newcommand{\R}{\mathbb R}
\newcommand{\N}{\mathbb N}
\newcommand{\C}{\mathbb C}
\newcommand{\Q}{\mathbb Q}
\newcommand{\Pow}{\mathcal P}
\newcommand{\Fix}{\operatorname{Fix}}
\newcommand{\Set}{\mathbf{Set}}
\newcommand{\Ctx}{\mathbf{Ctx}}
\newcommand{\Cls}{\mathbf{Cls}}
\newcommand{\id}{\mathrm{id}}
\newcommand{\BS}{\boldsymbol\Sigma}
\newcommand{\BP}{\boldsymbol\Pi}
\newcommand{\BD}{\boldsymbol\Delta}
\newcommand{\WF}{\mathrm{WF}}
\newcommand{\Tr}{\mathrm{Tr}}
\newcommand{\Baire}{\N^{\N}}
\newcommand{\up}{^{\uparrow}}
\newcommand{\dn}{^{\downarrow}}
\newcommand{\upa}[1]{^{\uparrow_{#1}}}
\newcommand{\OC}{\mathcal O(\C)}
\newcommand{\proj}{\operatorname{proj}}
\newcommand{\Car}{\operatorname{Car}}
\newcommand{\Hc}{\mathcal H}
\newcommand{\Om}{\Omega_T}
\newcommand{\tv}[2]{[\![#1\vdash#2]\!]}
\newcommand{\upset}{{\uparrow}}
\newcommand{\Span}{\operatorname{span}}
\newcommand{\wspan}{\overline{\operatorname{span}}^{\,w*}}

\title{\textbf{Deep Current Sets}}

\author{Fernando Tohmé \\
Instituto de Matem\'atica de Bah\'ia Blanca (INMABB)\\
CONICET--Universidad Nacional del Sur, Bah\'ia Blanca, Argentina\\
Departamento de Econom\'ia, Universidad Nacional del Sur, Bah\'ia Blanca, Argentina}

\date{}

\begin{document}
\maketitle

\begin{abstract}
Stronger assumptions about the flows a system admits can reveal new
consequences of evidence. We formalize this through families of closure operators
ordered by depth. A deep consequence follows from consistent evidence
under deeper assumptions, fails at the surface, and requires more than
the assumptions alone. Deep current sets are closures generated by
evidence with such consequences. We represent these structures in three
ways: by filtered contexts, in which observations test the currents (the
admissible flows); by explicit laws; and by intuitionistic truth values. Compactness
and chain conditions yield finite witnesses. Further results establish
descriptive complexity bounds, conditions for measurability, and
invariance under conservative changes of representation. In linear
contexts, deep consequences factor through the added laws, identifying
how restrictions on the admissible flows connect observations.
\end{abstract}



\section{Introduction}\label{sec:intro}

Observations from different sources can acquire new consequences when
additional assumptions connect the flows those sources measure.
A conservation law, for example, can make a reading taken in one part
of a system constrain another. The theory of consequence usually
studies one closure operator at a time, or compares two operators as
wholes. We ask a finer question: when the assumptions are strengthened,
which individual consequences of a given body of evidence are owed to
the strengthening, and to which evidence? To express this dependence,
let $X$ be a set of observations and let $c_t(A)$ denote the
consequences of evidence $A\subseteq X$ under the assumptions at depth
$t$. The depths form a partially ordered set $T$ with least element
$0$, the \emph{surface}. Greater depth means stronger assumptions, so
$s\leq t$ implies $c_s(A)\subseteq c_t(A)$. A partial order accommodates
several refinements of the same assumptions, including refinements that
are incomparable. Monotone families of closure operators over a chain
of degrees are familiar from the theory of graded consequence
\cite{gerla,chakraborty}. Our subject is different. It is what such a
family adds, isolated one body of evidence at a time.

A \emph{depth structure} requires each $c_t$ to be a closure operator,
so consequences contain the evidence, increase when evidence is added,
and remain the same after a second application of the operator. Within
such a structure, a \emph{deep consequence} requires both the evidence
and assumptions beyond those available at the surface. Writing
$B_r=c_r(\varnothing)$ for the background consequences of the depth-$r$
assumptions, we isolate this dependence by
\[
 D_r(A)=c_r(A)\setminus\bigl(c_0(A)\cup B_r\bigr),
\]
with $A$ required to remain consistent at $r$. A \emph{deep current set}
is a closure $C=c_r(A)$ with $D_r(A)\neq\varnothing$. The seed $A$ and
a witness $e\in D_r(A)$ identify how the stronger assumptions connect
the observations. Several seeds can generate the same closed set.
Consistency ensures that these connections are supported by feasible
evidence. This definition is the central new notion of the paper. It is
not the difference $c_r(A)\setminus c_0(A)$ of two closures. Removing
the background discards what the deeper assumptions establish unaided,
which is the plain failure of conservativity of depth $r$ over the
surface, and the consistency requirement discards what follows by
explosion. What remains is owed jointly to the evidence and to the
assumptions, and to neither alone. To our knowledge this separation has
not been isolated in the theory of closure operators, in formal concept
analysis, or in abstract consequence. The tools used below are
classical. They are applied to this notion, and each section answers a
question about it: how it is represented, where it sits logically, how
much evidence it needs, how definable it is, what preserves it, and
what form it takes for linear laws.

Section~\ref{sec:axioms} gives two representations that explain how this
dependence arises. In the first, a \emph{current} is a flow through the
system, and an observation is a reading taken on that flow. The
admissible currents form sets $Y_t$ that shrink as the assumptions
strengthen. A consequence holds along every admissible current that
satisfies the evidence. A new consequence therefore appears when deeper
assumptions eliminate all currents that satisfy the evidence and fail
the proposed consequence, while some current satisfying the evidence
survives. Theorem~\ref{thm:representation} shows that every depth
structure admits this interpretation, using proper closed sets as
canonical currents. It recovers all the prescribed consequences from
these currents. The construction draws on the relational
representation of closure operators in formal concept analysis
\cite{ganter,erne} and connects with abstract consequence, institutions
\cite{goguen}, and classifications \cite{barwise}. For a single
operator the representation is classical. The new point is that one
relation between observations and currents serves every depth: depth
removes currents and never changes the readings of a current that
remains. The whole family $(c_t)$ is thus carried by a single context
and a filtration of its currents, and a deep current set is the record
common to the deep currents that pass through its seed.

The second representation expresses the assumptions as explicit laws
$\ell_t$ within a single consequence operator $c$. In
Theorem~\ref{thm:internal}, the equality
$c_t(A)=c(A\cup\{\ell_t\})\cap X$ shows how evidence and a law jointly
produce consequences. For deep consequences to occur in this
representation, the closure must derive more from their combination
than their separate closures provide. Formula~\eqref{eq:deepjoin}
states this exactly, so that depth appears as a failure of additivity
of the closure. Proposition~\ref{prop:nodepth} confirms it by showing
that preservation of binary unions rules out depth in such a
representation. In particular, the closure of a topology carries no
depth, so the phenomenon is not a topological one at the level of
observations. The corresponding result for intersection-preserving
closures is the set-level form of a standard fact about nuclei on
Boolean algebras \cite{johnstoneStone}. When the surface describes
independent sources, a new consequence about a source from which no
evidence was supplied can witness the coupling introduced by the deeper
assumptions, provided it also lies outside their background
(Corollary~\ref{cor:cross}). This gives a criterion for depth that
requires no computation at the surface.

An implication can also be described by the collection of depths at
which it holds. Section~\ref{sec:truth} shows that these collections
are upward closed subsets of $T$ and form a Heyting algebra
(Theorem~\ref{thm:valued}). The resulting truth value records the
assumptions sufficient to validate an implication, including its behavior
across incomparable refinements. This is Kripke semantics over the depth
scale, realized by an internal closure operator in the functor topos
$\Set^T$ \cite{maclaneMoerdijk,elephant}. Over a chain of degrees,
valued consequence relations of this kind are studied in the theory of
graded consequence \cite{gerla,chakraborty}. What this section adds is
the logical position of depth. Open localizations recover the
individual levels. On a directed scale, double negation expresses that
the implication holds at some depth. A deep consequence is therefore an
implication that is not true while its double negation is true
(Corollary~\ref{cor:between}), and the feasibility and background
conditions determine which such implications yield depth certificates.
On a well-ordered scale, each implication that becomes valid has a least
depth, and these least depths satisfy a strong triangle inequality
(Corollary~\ref{cor:delta}).

The finiteness results of Section~\ref{sec:witness} explain when a
potentially infinite body of evidence has a finite certificate.
Theorem~\ref{thm:compact} applies compactness to the currents that fail
a proposed consequence. If their space is compact and the evidence has
closed tests, finitely many observations already exclude all of them.
The hypotheses treat evidence and conclusion differently, and
Example~\ref{ex:bands} shows that the hypothesis on the conclusion
cannot be weakened to closedness of its test.
Theorem~\ref{thm:stone} characterizes finitary depth structures through
compact spaces of currents with clopen tests, following the connection
between consequence and Stone-type representations
\cite{davey,johnstoneStone}; here all depths are represented at once,
as closed subspaces of one Stone space. Theorem~\ref{thm:testtop}
identifies a descending chain condition on sets of compatible currents
with compactness of every set of currents in a topology built from the
tests alone. This condition yields a finite seed with the same entire
closure and gives size bounds when the dimension is finite
(Theorem~\ref{thm:noeth}), so that depth certificates can then be taken
finite and of bounded size (Corollary~\ref{cor:finitecert}).
Compactness also explains why, under the continuity and openness
hypotheses of Theorem~\ref{thm:continuity}, a consequence valid at a
limit depth must already hold at an earlier level, whereas an exact
test can first become a consequence at the limit
(Example~\ref{ex:limitdepth}).

Universal quantification over currents has consequences for the
regularity of the sets it defines. Section~\ref{sec:descriptive} uses
descriptive set theory \cite{kechris,moschovakis} to establish sharp
complexity bounds. In Borel contexts, the deep consequences of analytic
evidence form a difference of two $\BP^1_2$ sets
(Theorem~\ref{thm:bounds}). Theorem~\ref{thm:sharp} realizes every
proper $\BP^1_2$ subset of a Polish space as a set of deep consequences,
even with open tests, two depths, and a $G_\delta$ seed. The bound is
therefore a property of depth and not of the method of proof. The stated
$F_\sigma$ and Noetherian hypotheses give lower complexity and
measurability, with the $F_\sigma$ result following from the
Arsenin--Kunugui theorem. The general assertion that all such sets of
deep consequences are universally measurable is independent of ZFC
(Theorem~\ref{thm:measurable}), and the dividing line falls between
$F_\sigma$ and $G_\delta$ seeds. These results identify conditions under
which the sets support measure-theoretic analysis. The section also
studies carriers, asking when the observations common to a family of
compatible currents coincide with the observations satisfied by one
current. The set of such currents is coanalytic and can be
$\BP^1_1$-complete (Theorem~\ref{thm:driver}).

A change of representation can re-express observations and alter the
currents visible to them. Section~\ref{sec:category} treats these changes
using morphisms of Chu spaces \cite{barr,pratt}, alongside the theory of
morphisms of formal contexts \cite{krotzsch,mori}. The factorization
theorem expresses each morphism as a restriction of currents followed
by a cover, within an orthogonal factorization system
\cite{borceux}. Its role here is to separate the one step at which a
change of representation can create consequences from a step at which
it cannot. Theorem~\ref{thm:invariance} gives the interpretation
relevant to depth. If a change is conservative at both the surface and
the depth being considered, it preserves and reflects certificates.
Conservativity at every level preserves the full truth value of each
implication. These conditions specify when the same dependence on
evidence and assumptions can be recovered after changing the
representation. Depth is thus a property of that dependence and not of
the chosen parameterization of the currents, although it does depend on
the filtration that assigns currents to depths.

Section~\ref{sec:linear} makes the interaction with laws explicit through
linear equations. Here currents are flows in the literal sense: vectors
that can be superposed and that are tested by linear functionals. In
finite dimension, the closures are pointed matroid
flats and admit bounded seeds \cite{oxley}. In the continuous
infinite-dimensional setting, the bipolar theorem yields descriptions
by weak$^*$-closed spans \cite{schaefer}. After the surface evidence is
fixed, a proposed consequence can still vary along the remaining
directions of freedom. Theorem~\ref{thm:lin-deep} shows that consequence
under an added law is equivalent to factorization of the corresponding
functional through that law on those directions. The conditions for
depth then express its dependence on both the law and the evidence.
This is where the opening question receives an explicit answer: a deep
consequence is a nonzero function of the law values on the freedom that
the evidence leaves, and it does not vanish on the freedom that the law
leaves. The examples include infinite evidence without finite
certificates and conservation laws on chain complexes. Finite-data
methods, algorithms, and applications are developed in the companion
manuscript.

We work within ZFC and use \emph{axiomatic}
for the specification of depth structures by closure and order
conditions. Throughout, $\Pow(X)$ denotes the power set of $X$.
For $I\subseteq X\times Y$, write $I_x=\{y:x\,I\,y\}$ and
$I^y=\{x:x\,I\,y\}$, and put $\upset t=\{s:s\geq t\}$.
Polish spaces and the boldface classes $\BS^1_n$, $\BP^1_n$, and
$\BD^1_n$ are as in \cite{kechris}. The symbols $\Baire$, $\Tr$, $[S]$,
and $\WF$ denote the Baire space $\N^\N$, the Polish space of trees on
$\N$, the infinite branches of a tree $S$, and the trees with no
infinite branch, respectively. Compactness is used without a
Hausdorff requirement. Evidence is a subset of $X$, consequence is
membership in a closure, and depth is an element of $T$. The
distinguished marker $\bot$ represents formal contradiction.

\section{Depth structures}\label{sec:axioms}

\subsection{The axioms}

\begin{definition}[Depth structure]\label{def:depth}
Let $(T,\leq)$ be a partially ordered set with least element $0$, the
\emph{depth scale}. A \emph{depth structure} on a set $X$ with a
distinguished element $\bot$ is a family of maps
$c_t:\Pow(X)\to\Pow(X)$, $t\in T$, such that for all $A,B\subseteq X$ and
$s,t\in T$:
\begin{enumerate}[label=\textup{(D\arabic*)}]
 \item $A\subseteq c_t(A)$;
 \item $A\subseteq B$ implies $c_t(A)\subseteq c_t(B)$;
 \item $c_t(c_t(A))=c_t(A)$;
 \item $c_t(\{\bot\})=X$;
 \item $c_t(\varnothing)\neq X$;
 \item $s\leq t$ implies $c_s(A)\subseteq c_t(A)$.
\end{enumerate}
An \emph{explanatory closure structure} is a depth structure with
$T=\{0\}$; we then write $c$ for $c_0$.
\end{definition}

The first three axioms have the usual meaning for a closure operator.
Extensivity (D1) says that stated evidence is available as a consequence;
monotonicity (D2) says that additional evidence cannot retract a
consequence; and idempotence (D3) says that deriving all consequences and
then deriving again adds nothing. The contradiction marker $\bot$ is
explosive by (D4), while (D5) rules out a theory that is already
inconsistent before any evidence is supplied. Finally, (D6) expresses
the direction of depth: increasing the restrictions on admissible
currents can only enlarge the set of consequences.

The elements of $E=X\setminus\{\bot\}$ are \emph{tokens}, the ordinary
observations to which the theory applies. A \emph{$t$-extent} is a set
$C$ satisfying $c_t(C)=C$; the family of all such closed sets is
$L_t=\Fix(c_t)$. A set $A$ is \emph{feasible at $t$} if it does not imply
contradiction, $\bot\notin c_t(A)$. The \emph{background}
$B_t=c_t(\varnothing)$ consists of the observations already entailed by
the level-$t$ assumptions alone, before evidence is added. These are
three different notions: closedness concerns completeness of a body of
observations, feasibility concerns consistency, and background concerns
what is available without evidence.

\begin{lemma}\label{lem:basic}
Let $s\leq t$ in $T$ and $A,B\subseteq X$.
\begin{enumerate}[label=(\roman*)]
 \item $A$ is infeasible at $t$ iff $c_t(A)=X$. Feasible sets consist of
 tokens, and $\varnothing$ is feasible at every depth.
 \item $L_t\subseteq L_s$, and $c_t(A)$ is the least $t$-extent containing
 $A$.
 \item $B_s\subseteq B_t$, and a set infeasible at $s$ is infeasible at
 $t$.
 \item If $B\subseteq c_t(A)$ then $c_t(B)\subseteq c_t(A)$.
\end{enumerate}
\end{lemma}
\begin{proof}
If $\bot\in c_t(A)$, monotonicity and idempotence give
$X=c_t(\{\bot\})\subseteq c_t(c_t(A))=c_t(A)$. Conversely, $X$ contains
$\bot$. Since $A\subseteq c_t(A)$, a feasible $A$ omits $\bot$, and
(D5) makes the empty evidence feasible. This proves (i).

For (ii), take $C$ closed at $t$. Then $C\subseteq c_s(C)\subseteq
c_t(C)=C$, so $C$ is also closed at $s$. By extensivity and
idempotence, $c_t(A)$ is itself a closed set containing $A$. Every
other such set $D$ contains $c_t(A)$ because $c_t(A)\subseteq c_t(D)=D$.

For (iii), apply (D6) first to $\varnothing$ and then to $A$.
In particular, if $c_s(A)=X$, the inclusion forces $c_t(A)=X$.
Finally, $B\subseteq c_t(A)$ implies
$c_t(B)\subseteq c_t(c_t(A))=c_t(A)$, proving (iv).
\end{proof}

\subsection{Deep consequences and deep current sets}

\begin{definition}\label{def:deep}
Let $r\in T$, $r\neq0$, and let $A$ be feasible at $r$. The set of
\emph{deep consequences} of $A$ at depth $r$ is
\[
 D_r(A)=c_r(A)\setminus\bigl(c_0(A)\cup B_r\bigr).
\]
A \emph{depth certificate} is a triple $(A,e,r)$ with $e\in D_r(A)$. A
\emph{deep current set} at depth $r$ is a set of the form $C=c_r(A)$ with
$A$ feasible at $r$ and $D_r(A)\neq\varnothing$; then $A$ is a \emph{seed}
of $C$ and each $e\in D_r(A)$ a \emph{witness}.
\end{definition}

The difference defining $D_r(A)$ removes two distinct sources of
triviality. First, $c_0(A)$ removes consequences that were already
available at the surface. Second, $B_r$ removes consequences supplied by
the depth-$r$ assumptions without any contribution from the evidence.
Feasibility prevents an inconsistent seed from certifying every token by
explosion. Thus a certificate $(A,e,r)$ singles out a \emph{joint}
contribution of evidence and depth, not just a consequence that happens
to be valid at level $r$. Since $D_r(\varnothing)=\varnothing$, a seed
that certifies depth is necessarily nonempty. Notice also that the
witness is a token: $A$ is feasible, so $\bot\notin c_r(A)$.

\begin{proposition}[Characterization]\label{prop:char}
A consistent $r$-extent $C$ is a deep current set at depth $r$ iff
$C\neq c_0(A)\cup B_r$ for some $A$ with $c_r(A)=C$. In particular $B_r$ is
never a deep current set, and there are none at depth $r$ if $c_r=c_0$.
\end{proposition}
\begin{proof}
For any $A$ with $c_r(A)=C$ we have $c_0(A)\cup B_r\subseteq C$ by (D6) and
(D2), and $A$ is feasible at $r$ because $C$ is consistent. So
$D_r(A)\neq\varnothing$ iff the inclusion is proper. If $C=B_r$, every such
$A$ gives $c_0(A)\cup B_r=B_r$.
\end{proof}

\begin{proposition}[Validity]\label{prop:interval}
Fix $A\subseteq X$ and $e\in X\setminus c_0(A)$. The sets
\[
 U_1=\{t:e\in c_t(A)\},\qquad
 U_2=\{t:e\in B_t\},\qquad
 U_3=\{t:A\text{ is infeasible at }t\}
\]
are upward closed in $T$, and $(A,e,r)$ is a depth certificate exactly for
$r\in U_1\setminus(U_2\cup U_3)$. This set is order-convex; if $T$ is
linearly ordered it is an interval.
\end{proposition}
\begin{proof}
Upward closure is (D6) and Lemma~\ref{lem:basic}(iii). The certificate
requires membership in $U_1$ and excludes the other two; $0\notin U_1$ by
hypothesis. The difference of two upward closed sets is order-convex.
\end{proof}

The order-convexity statement describes the possible range of depths for
a fixed pair $(A,e)$. Once $e$ becomes a consequence it remains one, but
it may cease to be a \emph{deep} consequence if it enters the background
or if the evidence becomes inconsistent. Hence a certificate may persist
through an interval of depths without persisting forever.

\subsection{Currents}

A \emph{current} is a flow: one way in which whatever the system
carries, be it charge, mass, goods, probability, or information, can
run through it. An observation is a reading taken on that flow, and a
current enters the theory only through the readings it gives. The
observations that hold along one current are thereby tied together,
because a single flow accounts for all of them. Moving to a deeper
level restricts which currents are admissible, typically through laws
of conservation or coupling. A current that remains admissible keeps
all its readings: depth removes currents and never alters them. The
vocabulary of the paper follows this picture. The currents admissible
at the surface obey only the surface assumptions, the \emph{deep}
currents obey more, and a deep current set is the record common to the
deep currents that pass through given evidence.

In Definition~\ref{def:context}
the currents form a bare set, and a reader may equally take them to be
states, models, or possible worlds; every statement below remains true
under that reading. We prefer the flow reading for two reasons. First,
it is literal in the linear contexts of Section~\ref{sec:linear}, where
currents are vectors that can be superposed, observations are values of
linear functionals, and the laws are typically conservation laws; no
such structure is assumed before that section. Second, it agrees with
the established uses of the word. An electrical current in a network,
and a current in the sense of de~Rham \cite{derham}, which is by
definition a linear functional on test forms, are likewise flows known
through the values that tests take on them.

\begin{definition}[Context]\label{def:context}
A \emph{context} $K=(X,Y,I)$ consists of a set $X$ of observations with
contradiction marker $\bot$, a nonempty set $Y$ of currents, and a
relation $I\subseteq X\times Y$. We write $x\,I\,y$ when observation $x$
holds along current $y$, and then say that $y$ satisfies $x$. Thus
$I^y=\{x\in X:x\,I\,y\}$ is the set of observations that hold along $y$,
its \emph{record}, and $I_x=\{y\in Y:x\,I\,y\}$ is the
\emph{test set} of $x$. We require $I_\bot=\varnothing$.

A \emph{filtered context} also specifies a nonempty set $Y_t\subseteq Y$
of admissible currents at each depth $t\in T$, with $Y_0=Y$ and
$Y_t\subseteq Y_s$ whenever $s\leq t$. The context at depth $t$ is
$K_t=(X,Y_t,I\cap(X\times Y_t))$.
\end{definition}

For evidence $A\subseteq X$, let $c_K(A)$ consist of the observations
true in every current that satisfies all of $A$. Applying this rule to
the restricted context $K_t$ gives
\[
 c_t(A):=c_{K_t}(A)
       =\bigcap_{\substack{y\in Y_t\\ A\subseteq I^y}} I^y,
 \qquad c_0=c_K .
\]
The last equality holds because $K_0=K$. The intersection takes place in
$X$. If no admissible current satisfies $A$, its value is $X$.

We write $A\up=\bigcap_{a\in A}I_a$ for the currents satisfying $A$
(its \emph{intent}) and $A\upa t=A\up\cap Y_t$ for those admissible at
$t$. For $B\subseteq Y$, write $B\dn=\bigcap_{y\in B}I^y$ for the
observations common to $B$. Thus $\varnothing\up=Y$,
$\varnothing\dn=X$, and $c_t(A)=(A\upa t)\dn$. The equivalence
$A\subseteq B\dn\iff B\subseteq A\up$ is the usual Galois connection
\cite{ganter}.

\smallskip
\noindent\emph{Example.}
Let $p$ and $q$ say that the first and second of two lights are on,
respectively, and let $X=\{p,q,\bot\}$. A current is a pair
$(u,v)\in\{0,1\}^2$, where $u=1$ means that it runs through the first
light and $v=1$ that it runs through the second. It satisfies $p$
exactly when $u=1$ and $q$ exactly when $v=1$. All four currents are
admissible at the surface, where the lights are on separate circuits.
At depth $1$ impose the law $u=v$, as when the lights are wired in
series: whatever runs through one runs through the other.
The evidence $A=\{p\}$ admits both $(1,0)$ and $(1,1)$ at the surface,
and only $(1,1)$ at depth $1$. Hence
\[
 c_0(\{p\})=\{p\},\qquad c_1(\{p\})=\{p,q\},\qquad
 c_1(\varnothing)=\varnothing .
\]
The last equality follows because $(0,0)$, the absence of flow, remains
admissible. Thus $q$ is a deep consequence of $\{p\}$ and $\{p,q\}$ is
the resulting deep current set, the record of the one deep current that
passes through the seed. The same surface context with $Y_1=Y$ would instead give
$c_1(\{p\})=\{p\}$. Specifying the deeper laws therefore adds
information to $c_K$.

\begin{theorem}[Representation by currents]\label{thm:representation}
\leavevmode
\begin{enumerate}[label=\textup{(\roman*)}]
\item Every filtered context induces a depth structure through
$c_t=c_{K_t}$. Evidence $A$ is feasible at $t$ if and only if
$A\upa t\neq\varnothing$.
\item Given any depth structure $(X,\bot,(c_t)_{t\in T})$, put
\[
 W_t=\{D\subsetneq X:c_t(D)=D\},\qquad
 x\,I\,D\ \Longleftrightarrow\ x\in D .
\]
Then $K=(X,W_0,I)$ with $Y_t=W_t$ is a filtered context, and its induced
closure satisfies $c_{K_t}=c_t$ at every depth. We call this the
\emph{canonical filtered context}.
\end{enumerate}
\end{theorem}
\begin{proof}
(i) Fix $t$. Every current in $A\upa t$ satisfies $A$, so
$A\subseteq c_t(A)$ (D1). If $A\subseteq A'$, every current satisfying
$A'$ also satisfies $A$. Intersecting over this smaller family gives
$c_t(A)\subseteq c_t(A')$ (D2). Moreover,
\[
 (c_t(A))\upa t=A\upa t .
\]
Indeed, a current in $A\upa t$ satisfies every observation common to
that family, hence all of $c_t(A)$. Conversely, a current in
$(c_t(A))\upa t$ satisfies $A$ by (D1). Taking the observations common
to either side gives $c_t(c_t(A))=c_t(A)$ (D3).

If $A\upa t$ is empty, $c_t(A)=X$. If it contains a current $y$, then
$c_t(A)\subseteq I^y$ and $\bot\notin I^y$. This proves the feasibility
criterion. In particular, $\{\bot\}$ has no satisfying current, so
$c_t(\{\bot\})=X$ (D4). Every current in the nonempty set $Y_t$ satisfies
the empty evidence, so $\bot\notin c_t(\varnothing)$ (D5).
Finally, $s\leq t$ implies $A\upa t\subseteq A\upa s$.
Every observation common to $A\upa s$ is therefore common to
$A\upa t$, which gives (D6).

(ii) Start with the prescribed operators $c_t$. The set
$c_t(\varnothing)$ is closed by (D3) and proper by (D5), so $W_t$ is
nonempty. Each $D\in W_t$ omits $\bot$, since otherwise
$X=c_t(\{\bot\})\subseteq c_t(D)=D$. If $s\leq t$ and $D\in W_t$,
then $D\subseteq c_s(D)\subseteq c_t(D)=D$. Hence $W_t\subseteq W_s$,
as required for a filtration on $W_0$.

Fix $A\subseteq X$ and put $C=c_t(A)$. A canonical current at depth
$t$ satisfies $A$ exactly when it is a proper $t$-closed set $D$ containing
$A$. Every such $D$ contains $C$, since $c_t(A)\subseteq c_t(D)=D$.
This proves $C\subseteq c_{K_t}(A)$. For the reverse inclusion, suppose
$x\notin C$. Then $C$ itself is a proper closed set that contains $A$
and omits $x$. Taking $D=C$ gives an admissible current witnessing
$x\notin c_{K_t}(A)$. If $C=X$, no proper closed set contains $A$ and
the empty intersection gives $X$. Thus $c_{K_t}(A)=c_t(A)$ in all cases.
\end{proof}

In the example, the canonical currents at depth $1$ are $\varnothing$
and $\{p,q\}$, the records of $(0,0)$ and $(1,1)$. The canonical
construction recovers the consequences of the law $u=v$. What couples the
two lights is a further modeling question. Different choices of currents
can yield the same closures. For instance, duplicating a current at every
depth where it occurs preserves all the intersections above. A deep
current set $C=c_r(A)$ consists of observations. Its intent
$C\upa r=A\upa r$ consists of the admissible currents satisfying those
observations, and $C$ is the part of their records that they share.

\subsection{Laws as observations}

The preceding representation encodes depth by removing currents.
Alternatively, depth may be encoded by adjoining explicit statements of
the assumptions in force. The next representation keeps a single closure
operator and changes the evidence by adding a distinguished law.

\begin{definition}\label{def:laws}
Let $(Z,\bot,c)$ be an explanatory closure structure. A \emph{system of
laws} over $T$ is a family $(\ell_t)_{t\in T}$ of elements of $Z$ such
that each $\{\ell_t\}$ is feasible and $\ell_s\in c(\{\ell_t\})$ for
$s\leq t$.
\end{definition}

\begin{theorem}[Internalization]\label{thm:internal}
Let $(Z,\bot,c)$ be an explanatory closure structure with a system of laws
$(\ell_t)$, and let $\bot\in X\subseteq Z$. Then
\[
 c_t(A)=c(A\cup\{\ell_t\})\cap X\qquad(A\subseteq X)
\]
is a depth structure on $X$, in which
\begin{equation}\label{eq:deepjoin}
 D_r(A)=X\cap\Bigl[c(A\cup\{\ell_r\})\setminus
 \bigl(c(A\cup\{\ell_0\})\cup c(\{\ell_r\})\bigr)\Bigr].
\end{equation}
Every depth structure on $X$ arises in this way, with
$Z=X\sqcup\{\ell_t:t\in T\}$.
\end{theorem}
\begin{proof}
Fix $t$ and put $H=c(A\cup\{\ell_t\})$. We have $A\subseteq H$ and $\ell_t\in H$. Thus
$A\subseteq H\cap X=c_t(A)$, and monotonicity follows from that of $c$.
For idempotence, notice that $(H\cap X)\cup\{\ell_t\}\subseteq H$.
Closing this set stays inside $c(H)=H$. Intersecting with $X$ gives
$c_t(c_t(A))\subseteq c_t(A)$, and extensivity gives the reverse inclusion.

Evidence containing $\bot$ has closure $Z$ before intersection with $X$.
The law alone is feasible, so $\bot\notin c_t(\varnothing)$. These
observations give (D4) and (D5). Finally, when $s\leq t$, the law $\ell_t$
entails $\ell_s$. Hence $A\cup\{\ell_s\}\subseteq H$, and closing and
intersecting with $X$ gives $c_s(A)\subseteq c_t(A)$. Substitution in
the definition of $D_r(A)$ yields \eqref{eq:deepjoin}.

Conversely, represent the depth structure by a filtered context
$(X,Y,I)$ using Theorem~\ref{thm:representation}, and adjoin to $X$ new
observations $\ell_t$ with test sets $I_{\ell_t}=Y_t$. Let $c$ be the
closure of the enlarged context. Then $\{\ell_t\}\up=Y_t\neq\varnothing$,
and $\ell_s\in c(\{\ell_t\})$ iff $Y_t\subseteq Y_s$. For $A\subseteq X$,
\[
 c(A\cup\{\ell_t\})\cap X=\{x\in X:A\up\cap Y_t\subseteq I_x\}=c_t(A).
 \qedhere
\]
\end{proof}

In the internalized description, $c(A\cup\{\ell_r\})$ is what evidence
$A$ and the level-$r$ law establish jointly. The set
$c(A\cup\{\ell_0\})$ contains what the evidence already establishes
under the surface law, while $c(\{\ell_r\})$ records what the stronger
law establishes by itself. Formula~\eqref{eq:deepjoin} removes both. A
deep consequence is therefore a consequence of the combination that
belongs to neither of these two sources separately. In this precise
sense, depth concerns an interaction between evidence and law rather than
a mere accumulation of assertions. The next proposition identifies
closures for which that interaction is absent.

\begin{proposition}[No depth without interaction]\label{prop:nodepth}
Let $c$ be an extensive, monotone, idempotent operator on $\Pow(Z)$.
\begin{enumerate}[label=(\roman*)]
 \item If $c(A\cup B)=c(A)\cup c(B)$ for all $A,B$, as for the closure of a
 topology, then every depth structure obtained from $c$ as in
 Theorem~\ref{thm:internal} has $D_r(A)=\varnothing$ for all $A$ and $r$.
 \item If $c(A\cap B)=c(A)\cap c(B)$ for all $A,B$, then
 $c(A)=A\cup c(\varnothing)$ for all $A$, and \textup{(i)} applies.
\end{enumerate}
\end{proposition}
\begin{proof}
(i) Additivity gives $c(A\cup\{\ell_r\})=c(A)\cup c(\{\ell_r\})\subseteq
c(A\cup\{\ell_0\})\cup c(\{\ell_r\})$. (ii) Since
$Z\setminus A\subseteq c(Z\setminus A)$,
\[
 c(A)\setminus A\subseteq c(A)\cap c(Z\setminus A)
 =c\bigl(A\cap(Z\setminus A)\bigr)=c(\varnothing),
\]
so $c(A)=A\cup c(\varnothing)$, which is additive.
\end{proof}

The two cases fail for related reasons. Under union additivity, joining
the evidence to the law can produce only the union of their separate
closures. Under preservation of finite intersections, the closure is even
more restricted: it only adjoins the fixed background $c(\varnothing)$.
Neither operation leaves room for the additional consequences isolated by
$D_r(A)$. Section~\ref{sec:truth} will use left exact operators in a
different role, acting on \emph{truth values} rather than directly on the
sets of observations.

\subsection{Independent surfaces}

A useful special case begins with sources of evidence that are modeled
independently at the surface. A product current consists of one current
in each source, with no relation imposed between them. Deeper
restrictions may couple the sources, so that the flow in one constrains
the flow in another. The product calculation below
explains why a non-background consequence concerning an untouched source
is then a witness of depth.

\begin{definition}\label{def:product}
Let $K^i=(X^i,Y^i,I^i)$, $i\in S$, be contexts with token sets $E^i$. Their
\emph{product} has observations $E\sqcup\{\bot\}$ with
$E=\bigsqcup_iE^i$, currents $Y=\prod_iY^i$, and $e\,I\,y$ iff
$e\,I^i\,y_i$ for $e\in E^i$.
\end{definition}

\begin{proposition}\label{prop:product}
Let $K$ be a product, $A\subseteq E$ feasible, and $A^i=A\cap E^i$. Then
$c_K(A)\cap E^i=c_{K^i}(A^i)\cap E^i$ for every $i$. In particular, if
$A^i=\varnothing$ then $c_K(A)\cap E^i$ is the background of $K^i$.
\end{proposition}
\begin{proof}
$A\up=\prod_i(A^i)\up$, with all factors nonempty. For $e\in E^i$ the
product is contained in $\{y:y_i\in I^i_e\}$ iff $(A^i)\up\subseteq I^i_e$.
\end{proof}

\begin{corollary}[Cross-source consequences are deep]\label{cor:cross}
Let $K$ be a filtered context whose surface $K_0$ is a product over $S$.
Let $A$ be feasible at depth $r\neq0$ and let $e\in E^i$ with
$A\cap E^i=\varnothing$. Then $e\in D_r(A)$ iff $e\in c_r(A)\setminus B_r$.
\end{corollary}
\begin{proof}
$A$ is feasible at $0$, so by Proposition~\ref{prop:product}
$e\in c_0(A)$ implies $e\in B_0\subseteq B_r$.
\end{proof}

\section{Depth as a truth value}\label{sec:truth}

The axioms can be read in a third way. Instead of a family of two-valued
consequence relations, a depth structure is one consequence relation whose
truth values record the depths at which an implication holds. These truth
values are those of a topos, and the notions of
Section~\ref{sec:axioms} acquire a logical meaning.

\subsection{Valued consequence}

For fixed evidence $A$ and token $x$, depth monotonicity makes the set
of levels at which $x$ follows from $A$ upward closed. It is therefore
natural to regard this set itself as the truth value of the implication
from $A$ to $x$. Let $\Om$ be the set of upward closed subsets of $T$,
ordered by inclusion. It is a complete lattice, with meets and joins
given by intersection and union, greatest element $1=T$, and least
element $\varnothing$. It is a Heyting algebra, with
\[
 U\Rightarrow V=\{t:\upset t\cap U\subseteq V\},\qquad
 \neg U=\{t:\upset t\cap U=\varnothing\}.
\]
It is Boolean only when $T=\{0\}$, and it is a chain when $T$ is linearly
ordered.

\begin{definition}\label{def:valued}
An \emph{$\Om$-valued consequence relation} on $(X,\bot)$ is a map
$\tv Ax$ from $\Pow(X)\times X$ to $\Om$ such that, writing
$\tv AB=\bigcap_{b\in B}\tv Ab$ (so that $\tv A\varnothing=T$),
\begin{enumerate}[label=\textup{(V\arabic*)}]
 \item $\tv Aa=1$ for $a\in A$, and $\tv{\{\bot\}}x=1$;
 \item $A\subseteq A'$ implies $\tv Ax\subseteq\tv{A'}x$;
 \item $\tv AB\cap\tv Bx\subseteq\tv Ax$;
 \item $\tv\varnothing\bot=\varnothing$.
\end{enumerate}
\end{definition}

Here the intersection in $\tv AB$ means that every member of $B$ is a
consequence of $A$ at the specified depth. Thus (V3) is the usual cut
rule: if $A$ entails every observation in $B$, and $B$ entails $x$, then
$A$ entails $x$. The value $1=T$ means validity at \emph{every} depth;
$\varnothing$ means validity at none. A nontrivial upward closed set
records exactly the levels at which the implication holds; its minimal
elements, when they exist, are the depths at which it first becomes
available.

\begin{theorem}[Depth structures are valued consequence relations]\label{thm:valued}
The assignments
\[
 \tv Ax=\{t\in T:x\in c_t(A)\},\qquad c_t(A)=\{x\in X:t\in\tv Ax\}
\]
are mutually inverse bijections between depth structures on $(X,\bot)$ over
$T$ and $\Om$-valued consequence relations on $(X,\bot)$.
\end{theorem}
\begin{proof}
Fix a depth $t$. Reading $t\in\tv Ax$ as $x\in c_t(A)$ translates
reflexivity and explosion in (V1) into (D1) and (D4), monotonicity
in (V2) into (D2), and consistency in (V4) into (D5). Upward closure
of the truth values says exactly that consequences persist under (D6).

It remains to relate cut, (V3), to idempotence. Starting with closures,
suppose $t\in\tv AB\cap\tv Bx$. The first membership says that every
member of $B$ is in $c_t(A)$. The second says $x\in c_t(B)$. Therefore
$x\in c_t(B)\subseteq c_t(c_t(A))=c_t(A)$, as cut requires.

Conversely, start with a valued relation and define $c_t$ by the second
formula. Set $B=c_t(A)$. By definition $t\in\tv AB$, so cut gives
$x\in c_t(A)$ for every $x\in c_t(B)$. This is one inclusion in (D3).
Extensivity applied to $B$ gives the other. The two constructions are
inverse because both read the same membership statement at each $t$.
\end{proof}

In these terms $A$ is feasible at $t$ iff $t\notin\tv A\bot$, the
background is described by $\tv\varnothing x$, and the three sets of
Proposition~\ref{prop:interval} are $\tv Ae$, $\tv\varnothing e$,
$\tv A\bot$.

\begin{corollary}[Depth functions]\label{cor:delta}
Let $T$ be well-ordered and let $T^\infty=T\cup\{\infty\}$ with $\infty$
greatest. Depth structures over $T$ correspond bijectively to functions
$\delta:\Pow(X)\times X\to T^\infty$ such that
\begin{enumerate}[label=(\roman*)]
 \item $\delta(A,a)=0$ for $a\in A$, and $\delta(\{\bot\},x)=0$;
 \item $A\subseteq A'$ implies $\delta(A',x)\leq\delta(A,x)$;
 \item $\delta(A,x)\leq\max\bigl\{\sup_{b\in B}\delta(A,b),\,
 \delta(B,x)\bigr\}$;
 \item $\delta(\varnothing,\bot)=\infty$,
\end{enumerate}
by $\delta(A,x)=\min\tv Ax$, with $\min\varnothing=\infty$ and
$\sup\varnothing=0$, and
$c_t(A)=\{x:\delta(A,x)\leq t\}$. In particular
$\delta(\{a\},x)$ satisfies the strong triangle inequality.
\end{corollary}
\begin{proof}
In a well-ordered set every upward closed set is $\varnothing$ or
$\upset t$ for a unique $t$, so $U\mapsto\min U$ is an order-reversing
bijection of $\Om$ onto $T^\infty$, under which intersections become
suprema. Conditions (i)--(iv) are (V1)--(V4).
\end{proof}

The numerical description is available only under the stated
well-ordering assumption: an upward closed truth value then has a least
level, unless it is empty. The value $\delta(A,x)=\infty$ means that $x$
does not follow from $A$ at any depth. The inequality in
Corollary~\ref{cor:delta} is a strong triangle inequality for the depth
of entailment; for pairs of tokens it is generally asymmetric. Its
cluster interpretation as a single-linkage ultrametric is developed in
the companion paper.

In the two-light example, $\tv{\{p\}}q=\{1\}$, whereas
$\tv{\varnothing}q=\varnothing$. The first value records that the law
makes $p$ sufficient for $q$. The second records that the law still
allows both lights to be off. In particular, the truth value of the
implication and the truth value of its conclusion carry different
information.

\subsection{The topos of the scale}

The valued consequence relation has a standard semantic home. Let
$\Set^T$ denote the category of covariant functors from the poset $T$
to sets. An object consists of a set $F(t)$ at each depth and compatible
transition maps $F(s)\to F(t)$ whenever $s\leq t$: its elements may vary
with the level of description. This is a functor topos. Its subobject
classifier $\Omega$ has $\Omega(t)$ equal to the upward closed subsets
of $\upset t$. Because $0$ is least, the global truth values identify
with $\Omega(0)=\Om$. A proposition whose truth value is $U\in\Om$
is forced precisely at the levels in $U$, and once forced it remains so
at every greater depth. This is the Kripke interpretation of the scale
\cite{maclaneMoerdijk}.

Let $\Delta X$ be the constant functor with value $X$. A subobject of
$\Delta X$ is a family $(A_t)_{t\in T}$ of subsets of $X$ that increases
with $t$, and a subset $A\subseteq X$ gives the constant subobject
$\Delta A$. The power object $P(\Delta X)$ has as elements at stage $t$ the
increasing families $(A_u)_{u\geq t}$.

\begin{proposition}[Internal closure]\label{prop:kripke}
Let $(c_t)$ be a depth structure on $X$ over $T$. The maps
\[
 (A_u)_{u\geq t}\longmapsto\bigl(c_u(A_u)\bigr)_{u\geq t}\qquad(t\in T)
\]
are the components of a morphism $\mathbf c:P(\Delta X)\to P(\Delta X)$ of
$\Set^T$ which is extensive, monotone, and idempotent in the internal
logic. For $A\subseteq X$ and $x\in X$, the sentence
$x\in\mathbf c(\Delta A)$ is forced at $t$ iff $x\in c_t(A)$; its truth
value is $\tv Ax$.
\end{proposition}
\begin{proof}
The family $(c_u(A_u))_{u\geq t}$ is increasing by (D2) and (D6), and the
maps commute with the restriction of families from $\upset t$ to
$\upset t'$ for $t\leq t'$, which are the transition maps of
$P(\Delta X)$. The internal order of $P(\Delta X)$ is inclusion at each
stage, so the three properties hold internally because (D1)--(D3) hold at
each $u$. An element $x\in X$ belongs at stage $t$ to a family
$(A_u)_{u\geq t}$ iff $x\in A_t$.
\end{proof}

The proposition packages all the levelwise operations into one internal
closure operator: its action at depth $t$ uses $c_t$, and the ordering of
the scale guarantees compatibility of these actions. To recover an
individual level, consider the upward closed set $\upset t$ as a
subterminal object of $\Set^T$. It determines the open subtopos
$\Set^{\upset t}$ and the Lawvere--Tierney operator
$j_t(U)=(\upset t\Rightarrow U)$ on truth values
\cite{maclaneMoerdijk,elephant}. This \emph{localization} means that
truth is evaluated after restricting attention to the levels above $t$.
Recall that $T$ is \emph{directed} if any two elements have a common
upper bound; in particular, every linearly ordered scale is directed.

\begin{proposition}[Levels are localizations]\label{prop:levels}
For $U\in\Om$ and $t\in T$:
\begin{enumerate}[label=(\roman*)]
 \item $j_t(U)=1$ iff $t\in U$. Hence $x\in c_t(A)$ iff
 $j_t\tv Ax=1$: consequence at depth $t$ is consequence in the open
 subtopos $\Set^{\upset t}$. In particular $x\in c_0(A)$ iff $\tv Ax=1$.
 \item If $T$ is directed, $\neg\neg U=1$ iff $U\neq\varnothing$. Hence
 $\neg\neg\tv Ax=1$ iff $x\in c_t(A)$ for some $t$.
 \item If $T$ has a greatest element $R$, then $\neg\neg=j_R$, and
 $x\in c_R(A)$ iff $\neg\neg\tv Ax=1$.
\end{enumerate}
\end{proposition}
\begin{proof}
(i) $j_t(U)=\{s:\upset s\cap\upset t\subseteq U\}$. If $t\in U$ then
$\upset t\subseteq U$ and $j_t(U)=T$. If $j_t(U)=T$ then $t\in j_t(U)$,
that is, $\upset t\subseteq U$. (ii) $\neg\neg U=\{s:\upset s'\cap U\neq
\varnothing\text{ for all }s'\geq s\}$. If $u\in U$ and $s'\in T$, an
upper bound of $u$ and $s'$ lies in $\upset s'\cap U$; so $\neg\neg U=T$.
If $U=\varnothing$ then $\neg\neg U=\varnothing$. (iii) Here
$\upset s\cap\upset R=\{R\}$ for all $s$, so $j_R(U)$ is $T$ or
$\varnothing$ according as $R\in U$ or not, that is, as $U\neq\varnothing$
or not.
\end{proof}

\begin{corollary}[Depth lies between truth and double negation]\label{cor:between}
Let $T$ be directed, $A\subseteq X$, and $e\in X$. If $e$ is a deep
consequence of $A$ at some depth, then
\[
 \tv Ae\neq1\qquad\text{and}\qquad\neg\neg\tv Ae=1 .
\]
Conversely, if $\tv Ae\neq1$ and at some depth $e$ follows from $A$ while
$A$ is feasible and $e$ is not background, that is,
$\tv Ae\not\subseteq\tv\varnothing e\cup\tv A\bot$, then $e\in D_r(A)$
for some $r$. If $T=\{0\}$ there are no deep
consequences.
\end{corollary}
\begin{proof}
$(A,e,r)$ is a certificate iff $r\in\tv Ae$, $0\notin\tv Ae$, and
$r\notin\tv\varnothing e\cup\tv A\bot$. An upward closed set contains $0$
iff it equals $T$. Apply Proposition~\ref{prop:levels}(i) and (ii).
\end{proof}

These propositions distinguish three logical situations. An implication
may hold at the surface, in which case its truth value is $1$; it may
hold at some deeper level but not at the surface; or it may hold at no
level. On a directed scale, double negation detects whether the truth
value is nonempty, and a greatest level, when present, detects the same
condition. A deep consequence must occupy the intermediate logical case,
but this is \emph{not sufficient} by itself: the evidence must be feasible
and the consequence must not be background. Those additional conditions
are precisely the exclusions in Definition~\ref{def:deep}.

For a linearly ordered scale, $\Om$ is a chain and the associated logic
is that of linear Kripke frames, related to the logic of G\"odel and
Dummett \cite{dummett}. On a nondirected scale, it may happen that two
refinements have no common refinement; double-negation truth then
requires a consequence to be reachable beyond \emph{every} depth, rather
than merely beyond one depth.

There is no conflict with Proposition~\ref{prop:nodepth}. The internal
closure $\mathbf c$ acts on families of subsets of observations. It is
not a Lawvere--Tierney topology. The operators $j_t$ and $\neg\neg$, by
contrast, act on truth values and describe the localizations through
which the external closures $c_t$ are recovered.

\section{How much evidence is needed}\label{sec:witness}

The existence of a consequence does not, in general, mean that a finite
part of the evidence suffices to establish it. This matters particularly
when evidence is an infinite family of measurements or equations. We
first work with a single context and later apply the criteria to the
individual levels $K_t$ of a filtered context. Two kinds of compactness
will appear: ordinary topological compactness of relevant sets of
currents, and a descending chain condition on their intents.

\subsection{A finiteness criterion}

A closure $c$ on $X$ is \emph{finitary} if
$c(A)=\bigcup\{c(F):F\subseteq A\text{ finite}\}$ for all $A$.

\begin{theorem}[Finite seeds from compactness]\label{thm:compact}
Let $K$ be a context, $\tau$ a topology on $Y$, $A$ a set of observations
whose test sets are $\tau$-closed, and $e$ an observation such that
$Y\setminus I_e$ is $\tau$-compact. If $e\in c(A)$, then $e\in c(F)$ for
some finite $F\subseteq A$.
\end{theorem}
\begin{proof}
Write $Z=Y\setminus I_e$ for the currents that would refute $e$.
For each $a\in A$, the set $Z\setminus I_a$ is relatively open in $Z$.
These open sets cover $Z$: a point missed by all of them would satisfy
every $a\in A$ and refute $e$, contrary to $e\in c(A)$. Compactness
gives a finite subcover indexed by $F\subseteq A$. Every current
satisfying $F$ therefore lies outside $Z$, which is exactly $e\in c(F)$.
\end{proof}

The finite subset can depend on the conclusion. For example, take
$Y=\{0,1\}^{\N}$ with its product topology, and let $p_n$ assert that
coordinate $n$ equals $1$. With $A=\{p_n:n\in\N\}$, each $p_n$ has the
one-element witness $\{p_n\}$. Yet no finite $F\subseteq A$ has the same
closure as $A$: an untested coordinate can still be $0$. The chain
condition below gives the stronger conclusion that a single finite
subset preserves the entire closure.

\subsection{First instance: compact currents and open tests}

Call an observation \emph{closed}, \emph{open}, or \emph{clopen} according
to its test set, for a given topology on $Y$.

\begin{corollary}\label{cor:compact}
If $Y$ is compact, $A$ consists of closed observations, and $e$ is open,
then $e\in c(A)$ implies $e\in c(F)$ for a finite $F\subseteq A$. In
particular an infeasible set of closed observations has a finite infeasible
subset.
\end{corollary}
\begin{proof}
A closed subset of a compact space is compact. For the second statement
take $e=\bot$, whose test set is empty.
\end{proof}

\begin{theorem}[Stone-type representation]\label{thm:stone}
A depth structure has every $c_t$ finitary iff it is induced by a filtered
context with a topology on $Y$ for which $Y$ is a Stone space
\textup{(}compact, Hausdorff, zero-dimensional\textup{)}, every $Y_t$ is
closed, and every observation is clopen. If $X$ is countable, $Y$ can be
taken to be a closed subset of the Cantor space; if $X$ is finite, $Y$ can
be taken finite.
\end{theorem}
\begin{proof}
If the structure is so induced, each $Y_t$ is compact with clopen tests,
and Corollary~\ref{cor:compact} applies to every $e\in c_t(A)$. Conversely
take the canonical filtered context of Theorem~\ref{thm:representation}
with the topology induced on $W_0$ by the product $2^X$. A set $D$ is a
$t$-extent of a finitary $c_t$ iff $c_t(F)\subseteq D$ for every finite
$F\subseteq D$, and it is proper iff $\bot\notin D$. Hence
\[
 W_t=\{D:\bot\notin D\}\cap
 \bigcap_{F\text{ finite},\ e\in c_t(F)}
 \{D:F\not\subseteq D\text{ or }e\in D\}
\]
is an intersection of clopen subsets of $2^X$. So $W_0$ is a Stone space,
each $W_t$ is closed in it, and each test set $\{D:x\in D\}$ is clopen.
\end{proof}

In the canonical construction, a current is a proper closed set and its
test against a token $x$ is the coordinate condition $x\in D$ in the
product $2^X$. Finitariness makes the set of admissible currents closed
under the product topology. Conversely, compactness of each level and
clopenness of the tests give finite witnesses. For a single level, this
recovers the familiar relation between finitary logical consequence and
compact spaces of propositional models.

\subsection{Second instance: the chain condition}

\begin{definition}\label{def:noeth}
A context is \emph{Noetherian} if there is no infinite strictly decreasing
sequence of intents $A_0\up\supsetneq A_1\up\supsetneq\cdots$. Its
\emph{dimension} is the supremum of the $q$ for which there is a chain
$A_0\up\supsetneq\cdots\supsetneq A_q\up\neq\varnothing$. The \emph{test
topology} $\tau_K$ is the coarsest topology on $Y$ in which every test set
is closed.
\end{definition}

\begin{theorem}[The chain condition is a compactness condition]\label{thm:testtop}
For a context $K$ the following are equivalent:
\begin{enumerate}[label=(\roman*)]
 \item $K$ is Noetherian;
 \item $(Y,\tau_K)$ is a Noetherian topological space;
 \item every subset of $Y$ is $\tau_K$-compact.
\end{enumerate}
\end{theorem}
\begin{proof}
(ii)$\Leftrightarrow$(iii) holds for every topological space
\cite[Ch.~I, Ex.~1.7, and Ch.~II, Ex.~2.13]{hartshorne}. If every subset
is compact and $V_1\subsetneq V_2\subsetneq\cdots$ are open, then
$\bigcup_nV_n$ is covered by the $V_n$, so the chain stops. Conversely,
every subspace of a Noetherian space is Noetherian, and an open cover of a
Noetherian space has a finite subcover, because the finite unions of its
members include a maximal one. (ii)$\Rightarrow$(i): intents are
$\tau_K$-closed. (i)$\Rightarrow$(ii): let $\mathcal U$ be the family of
finite unions of intents. Since $A\up\cap B\up=(A\cup B)\up$, the family
$\mathcal U$ is closed under finite intersections. We claim that
$\mathcal U$ has no infinite strictly decreasing sequence. Otherwise, by
(i), there is an intent $D$, minimal among the intents that contain all
members of such a sequence $F_1\supsetneq F_2\supsetneq\cdots$. Write
$F_2=D_1\cup\dots\cup D_k$ with intents $D_i$; since $F_2\subsetneq D$,
each $D_i\subsetneq D$. For $n\geq2$ we have
$F_n=\bigcup_i(F_n\cap D_i)$ with $F_n\cap D_i\in\mathcal U$. If each
sequence $(F_n\cap D_i)_n$ were eventually constant, so would be $(F_n)_n$.
Hence some $D_i$ contains an infinite strictly decreasing sequence of
members of $\mathcal U$, contradicting the minimality of $D$. It follows
that $\mathcal U$ is closed under arbitrary intersections, each being equal
to a finite one. As $\mathcal U$ contains the test sets and consists of
$\tau_K$-closed sets, it is the family of all $\tau_K$-closed sets, and it
satisfies the descending chain condition.
\end{proof}

The test topology is constructed from the tests themselves, rather than
chosen independently of the relation. The equivalence shows that a
descending chain condition on the families of compatible currents has the
same compactness consequence as a Noetherian topology. In that topology
every subset, including the complement of any test, is compact. Thus
Theorem~\ref{thm:compact} applies to every evidence set and consequence.
The chain condition also bounds the size of a seed when the dimension is
finite.

\begin{theorem}[Seeds with the same currents]\label{thm:noeth}
In a Noetherian context every $A\subseteq X$ has a finite subset $F$ with
$F\up=A\up$, hence $c(F)=c(A)$; so $c$ is finitary and every extent is
finitely generated. If the dimension is $q<\infty$, a feasible $A$ has such
an $F$ with $|F|\leq q$, and an infeasible $A$ has an infeasible subset of
size at most $q+1$.
\end{theorem}
\begin{proof}
Put $F_0=\varnothing$. If some $a\in A$ has $F_k\up\not\subseteq I_a$, let
$F_{k+1}=F_k\cup\{a\}$, so that $F_{k+1}\up\subsetneq F_k\up$; otherwise
stop. The construction stops, at some $F=F_k$ with $F\up\subseteq A\up$,
and the reverse inclusion holds since $F\subseteq A$. The intents
$F_0\up\supsetneq\cdots\supsetneq F_k\up$ form a chain in which all members
are nonempty if $A$ is feasible, and all but the last otherwise.
\end{proof}

The seed construction is a finite descent: start with no evidence and
add an observation only when it strictly reduces the set of compatible
currents. Noetherianity prevents this process from continuing
indefinitely, while the dimension counts the possible strict reductions
before a nonempty intent is reached. For a feasible seed, at most $q$
reductions are needed; an infeasible seed may require one further step.

Affine equations in finitely many unknowns, and polynomial equations by
the Hilbert basis theorem \cite[Ch.~I]{hartshorne}, give Noetherian
contexts even when $Y$ is not compact in its usual topology. Conversely,
clopen tests on an infinite product $2^V$ give a compact context that is
not Noetherian. The two finiteness mechanisms are therefore related, but
not identical as hypotheses.

\subsection{Certificates, and the limits of the criterion}

\begin{corollary}[Finite certificates]\label{cor:finitecert}
Let $(A,e,r)$ be a depth certificate in a filtered context. Suppose that
$K_r$ is Noetherian, or that $Y_r$ carries a topology in which the tests of
the members of $A$ are closed and $Y_r\setminus I_e$ is compact. Then
$(F,e,r)$ is a depth certificate for some finite $F\subseteq A$, with
$|F|\leq q$ if $K_r$ has dimension $q$.
\end{corollary}
\begin{proof}
Choose a finite $F\subseteq A$ with $e\in c_r(F)$, by
Theorem~\ref{thm:noeth} or Theorem~\ref{thm:compact}. It is feasible at
$r$ as a subset of $A$, and $e\notin c_0(F)\cup B_r$ because
$c_0(F)\subseteq c_0(A)$.
\end{proof}

\begin{example}[Closed bands]\label{ex:bands}
Let $Y=\R$ and fix $\varepsilon>0$. Let $a_n$, $n\geq1$, have test set
$[0,\varepsilon+1/n]$, and let $e$ have test set
$[-\varepsilon,\varepsilon]$. Then $e\in c(\{a_n:n\geq1\})$, because the
intent of the evidence is $[0,\varepsilon]$, but $e\notin c(F)$ for every
finite $F$. All tests are closed, and the intent of every nonempty set of
the $a_n$ is compact; but the complement of the test of $e$ is not
compact. So closedness of the test of the consequence does not suffice in
Theorem~\ref{thm:compact}, and tolerance bands with non-strict
inequalities need not admit finite certificates from infinite evidence. For finite evidence in $\R^q$ each
consequence has a certificate of at most $2q$ bands.
\end{example}

Example~\ref{ex:entire} gives a deep current set, in a closed linear
context, none of whose certificates has a finite seed.

\subsection{Limit depths}

With infinitely many levels there is a second finiteness question:
can a consequence first appear exactly at a limit depth? The issue is
whether compatibility at that depth is already determined by earlier
restrictions. A filtered context is \emph{continuous at $t\neq0$} if
$Y_t=\bigcap_{s<t}Y_s$ and the set $\{s:s<t\}$ is directed, as it is for
a linearly ordered scale.

\begin{theorem}[Continuity of consequence]\label{thm:continuity}
Let $K$ be a filtered context with a compact topology on $Y$ in which
every level $Y_s$ is closed, and suppose $K$ is continuous at $t$. Let $A$
be a set of closed observations and $e$ an open observation. Then
\[
 e\in c_t(A)\iff e\in c_s(A)\ \text{for some }s<t .
\]
In particular $A$ is infeasible at $t$ iff it is infeasible at some $s<t$.
\end{theorem}
\begin{proof}
One direction is (D6). For the other, $A\upa t=\bigcap_{s<t}A\upa s$ is an
intersection of closed sets. If it lies in the open set $I_e$, the closed
sets $A\upa s\setminus I_e$ have empty intersection, so finitely many of
them do, and by directedness one of them is empty.
\end{proof}

At a continuous depth, a compact family of admissible currents cannot
lose all counterexamples to an \emph{open} test for the first time at the
limit: compactness would already eliminate them at an earlier level. The
same reasoning treats infeasibility, since the contradiction marker has
an empty, hence open, test set. This explains the behavior of the sets
$U_1,U_2,U_3$ in Proposition~\ref{prop:interval}. The examples below
separate the roles of openness and compactness.

\begin{example}[A consequence born at a limit]\label{ex:limitdepth}
Let $T=\{0,1,2,\dots,\omega\}$, $Y=[0,1]$, $Y_n=[0,1/n]$ for
$1\leq n<\omega$, and $Y_\omega=\{0\}$. Let $e$ have test set $\{0\}$, the
exact equation $y=0$. Then $e\in B_\omega$ and $e\notin B_n$ for
$n<\omega$. The observation $e$ is closed and not open. With the test set
$[0,\varepsilon)$ instead, $e\in B_n$ as soon as $1/n<\varepsilon$.
\end{example}

\begin{example}[Inconsistency in the limit]\label{ex:limitincons}
Let $Y=(0,1]$ and $Y_n=(0,1/n]$, closed in $Y$. Every finite level is
nonempty and $\bigcap_nY_n=\varnothing$, so the sequence has no continuous
extension to $\omega$: the laws are finitely satisfiable and jointly
unsatisfiable. Here $Y$ is not compact.
\end{example}

An exact test can first become a consequence at a limit depth, after a
sequence of refinements; under the hypotheses of
Theorem~\ref{thm:continuity}, a test with a strict tolerance cannot.

\section{How definable is depth}\label{sec:descriptive}

The preceding results ask whether consequences have finite
certificates. We now ask a different question: how complex can the set of
all consequences be when observations and currents carry standard
measurable structures? Even a Borel compatibility relation need not give
a Borel consequence set, because consequence contains a universal
quantifier over admissible currents.

A \emph{Borel filtered context} is a filtered context in which $X$ and
$Y$ are Polish spaces, $\bot$ is an isolated point of $X$, $I$ is a
Borel subset of $X\times Y$, and every $Y_t$ is Borel in $Y$. It is
\emph{closed} (\emph{open}) if $I$ is.

\subsection{Upper bounds and their sharpness}

\begin{theorem}[Upper bounds]\label{thm:bounds}
In a Borel filtered context, for $A\subseteq X$, $t\in T$, and $n\geq1$:
\begin{enumerate}[label=(\roman*)]
 \item if $A\in\BS^1_n$ then $A\upa t\in\BP^1_n$, and if $A\in\BP^1_n$
 then $A\upa t\in\BP^1_{n+1}$; likewise for $B\mapsto B\dn$;
 \item if $A$ is analytic then $c_t(A)\in\BP^1_2$, and $D_r(A)$ is a
 difference of two $\BP^1_2$ sets;
 \item if $A\upa t$ is analytic, in particular if $A$ is countable, then
 $c_t(A)$ is coanalytic;
 \item if all sections $I_x$, $I^y$ and the level $Y_t$ are closed, then
 $A\upa t$ and $c_t(A)$ are closed for arbitrary $A$.
\end{enumerate}
\end{theorem}
\begin{proof}
For (i), failure of membership in $A\upa t$ has a witness:
either $y\notin Y_t$, or some $a\in A$ satisfies $(a,y)\notin I$.
The first condition is Borel. The second projects the set of pairs
$(a,y)$ meeting the displayed requirements onto $Y$. If $A$ is
$\BS^1_n$, this projection stays in $\BS^1_n$. If $A$ is $\BP^1_n$,
the projection is in $\BS^1_{n+1}$. Taking complements gives the
claimed bounds. Interchanging observations and currents gives the
corresponding bounds for $B\dn$.

For (ii), analytic evidence thus has coanalytic intent. A second
application of (i), now to $(A\upa t)\dn$, places $c_t(A)$ in
$\BP^1_2$. In the formula for $D_r(A)$ the two sets removed,
$c_0(A)$ and $c_r(\varnothing)$, are also $\BP^1_2$.
Their union stays in that class, giving the difference bound.

For (iii), if the intent itself is analytic, just one application
of the first bound gives a coanalytic closure. Countable evidence
has Borel intent because $Y_t\cap\bigcap_{a\in A} I_a$ is a countable
intersection of Borel sets. Finally, under the closed-section hypotheses
of (iv), the intersections defining both the intent and its closure are
intersections of closed sets, even for uncountable evidence.
\end{proof}

\begin{theorem}[Sharpness for open tests]\label{thm:sharp}
\leavevmode
\begin{enumerate}[label=(\roman*)]
 \item There is an open Borel context whose background $c(\varnothing)$ is
 $\BP^1_1$-complete.
 \item Let $X_0$ be a Polish space and $P\subsetneq X_0$ a $\BP^1_2$ set.
 There is an open Borel filtered context with $T=\{0,1\}$ and
 $X=X_0\sqcup\Baire\sqcup\{\bot\}$ in which the clopen seed $A=\Baire$ is
 feasible at depth $1$ and $D_1(A)=P$.
 \item In \textup{(ii)} the summand $\Baire$ can be replaced by the unit
 interval $[0,1]$ and the seed by the $G_\delta$ set
 $A=[0,1]\setminus\Q$, with the same conclusion $D_1(A)=P$. If $X_0$ is
 compact, so is $X$.
\end{enumerate}
In particular, if $X_0$ is uncountable, $D_1(A)$ can be chosen in
$\BP^1_2\setminus\BS^1_2$.
\end{theorem}
\begin{proof}
(i) Let $X=\Tr\sqcup\{\bot\}$, $Y=\Baire$, and $S\,I\,y$ iff
$y\notin[S]$, that is, iff some initial segment of $y$ is not in $S$. The
relation is open, and $c(\varnothing)\cap\Tr=\{S:[S]=\varnothing\}=\WF$,
which is $\BP^1_1$-complete \cite[\S27, \S32]{kechris}.

(ii) We construct a counterexample to the observation $x$ precisely
when $x\notin P$. A counterexample will be a current $(x,z)$ satisfying
all the evidence. The second coordinate $z$ witnesses membership in
a projection. One additional surface current $*$ will keep every
$x\in X_0$ out of the surface closure.

Choose a coanalytic $Q\subseteq X_0\times\Baire$ whose projection to
$X_0$ is $X_0\setminus P$; it is nonempty. Its complement is the projection
of a closed subset of $\Baire\times(X_0\times\Baire)$; let $R$ be the
complement of that closed set, so that $R$ is open and
$Q=\{y:\forall w\in\Baire\ (w,y)\in R\}$. Let
\[
 Y_1=X_0\times\Baire,\qquad Y_0=Y_1\sqcup\{*\},
\]
with $*$ an isolated point, and define $I$ by
\begin{align*}
 x\,I\,(x',z)&\iff x\neq x', & x\,I\,*&\ \text{never}
 &&(x\in X_0),\\
 w\,I\,y&\iff(w,y)\in R, & w\,I\,*&\ \text{always}
 &&(w\in\Baire),
\end{align*}
and $I_\bot=\varnothing$. Then $I$ is open and $Y_1$ is clopen in $Y_0$.
For $A=\Baire$ we get $A\upa1=Q\neq\varnothing$ and
$A\upa0=Q\cup\{*\}$. Hence $\Baire\subseteq c_0(A)$ and
$c_0(A)\cap X_0=\varnothing$, since no $x\in X_0$ is compatible with $*$.
For $x\in X_0$,
\[
 x\in c_1(A)\iff\forall(x',z)\in Q\ (x\neq x')\iff x\notin\proj_{X_0}Q
 \iff x\in P,
\]
and $x\notin B_1$ because $x$ is incompatible with $(x,z)\in Y_1$. So
$D_1(A)=P$.

(iii) The set $J=[0,1]\setminus\Q$ is homeomorphic to $\Baire$
\cite[7.7]{kechris}; fix a homeomorphism $h:\Baire\to J$. The image of $R$
under $h\times\id$ is relatively open in $J\times Y_1$, so it is the trace
of an open set $\tilde R\subseteq[0,1]\times Y_1$. Repeat the construction
with $[0,1]$ in place of $\Baire$ and $\tilde R$ in place of $R$. For
$A=J$ we again get $A\upa1=Q$ and $A\upa0=Q\cup\{*\}$, and the computation
for $x\in X_0$ is unchanged. For $w\in[0,1]$ we have $w\,I\,*$, so
$w\in c_0(A)$ iff $Q\subseteq I_w$ iff $w\in c_1(A)$. Hence no point of
$[0,1]$ is a deep consequence, and $D_1(A)=P$.

For the last assertion take $P\in\BP^1_2\setminus\BS^1_2$, which exists in
every uncountable Polish space \cite[\S37]{kechris}.
\end{proof}

The bound in Theorem~\ref{thm:bounds} arises from alternating
quantifiers: to determine the currents satisfying all the evidence one
must exclude a possible counterexample observation; to determine the
observations shared by those currents one quantifies over currents again.
Theorem~\ref{thm:sharp} shows that this complexity is not merely an
artifact of the proof.

Under the
closed-section hypotheses of Theorem~\ref{thm:bounds}(iv), extents remain
closed. For open compatibility, however, even the background can be
properly coanalytic, and deep consequences can realize the indicated
$\BP^1_2$ complexity. This is a different issue from the compactness
criterion of Section~\ref{sec:witness}, where openness of a consequence's
test assists in producing \emph{finite} witnesses.

\subsection{Tame evidence}

The example in Theorem~\ref{thm:sharp}(iii) uses a $G_\delta$ seed,
even when the observation space is compact. The next result explains why
this choice matters: an $F_\sigma$ seed, under the stated regularity
assumptions, has a Borel set of compatible currents. One quantifier
alternation is then avoided.

\begin{theorem}[$F_\sigma$ evidence in $\sigma$-compact spaces]\label{thm:fsigma}
Let $K$ be a Borel filtered context in which $X$ is $\sigma$-compact and
every set $I^y$ is a $G_\delta$ subset of $X$, as when $K$ is open or
closed. Let $A\subseteq X$ be an $F_\sigma$ set; for instance $A$ may be
open, closed, or countable. Then $A\upa t$ is Borel and $c_t(A)$ is
coanalytic for every $t$, and $D_r(A)$ is a difference of two coanalytic
sets.
\end{theorem}
\begin{proof}
The set $\{(y,x)\in Y\times X:x\in A,\ (x,y)\notin I\}$ is Borel, and its
section at $y$ is $A\setminus I^y$, an $F_\sigma$ subset of a
$\sigma$-compact space, hence a countable union of compact sets. By the
theorem of Arsenin and Kunugui \cite[18.18]{kechris}, a Borel set all of
whose sections are countable unions of compact sets has a Borel
projection. So $Y\setminus A\up$ is Borel, and
$A\upa t=A\up\cap Y_t$ is Borel. The rest is
Theorem~\ref{thm:bounds}(iii), applied to $A$ and to $\varnothing$.
\end{proof}

A second source of tameness is the chain condition.

\begin{corollary}\label{cor:tame}
In a Borel filtered context whose levels $K_0$ and $K_r$ are Noetherian,
$D_r(A)$ is a difference of two coanalytic sets for every $A\subseteq X$.
\end{corollary}
\begin{proof}
By Theorem~\ref{thm:noeth} every intent at these levels is the intent of a
finite set; apply Theorem~\ref{thm:bounds}(iii).
\end{proof}

\subsection{Measurability}

Definability has a direct implication for statistical interpretation.
To assign a probability to the event that an observation is a deep
consequence of given evidence, the set $D_r(A)$ must be measurable for
the probability distribution under consideration. \emph{Universal}
measurability requires this for every completed Borel probability measure
on the observation space. The following theorem separates conditions
under which that property follows in ZFC from conditions under which it
can fail in a model of set theory.

\begin{theorem}[Measurability of depth]\label{thm:measurable}
\leavevmode
\begin{enumerate}[label=(\alph*)]
 \item \textup{(ZFC.)} In a Borel filtered context $D_r(A)$ is universally
 measurable and has the Baire property if $A$ is countable; if $X$ is
 $\sigma$-compact, the sets $I^y$ are $G_\delta$, and $A$ is $F_\sigma$;
 or if the levels $K_0$ and $K_r$ are Noetherian.
 \item If $V=L$, there are an open Borel filtered context with
 $T=\{0,1\}$ and $X$ compact, a $G_\delta$ seed $A$, and a Borel
 probability measure $\mu$ on $X$ such that $D_1(A)$ is not
 $\mu$-measurable; likewise one in which $D_1(A)$ lacks the Baire
 property.
 \item If every $\BS^1_2$ set of reals is Lebesgue measurable, then in
 every Borel filtered context $D_r(A)$ is universally measurable for every
 analytic $A$.
\end{enumerate}
Hence, if ZFC is consistent, it neither proves nor refutes the statement
``in every Borel filtered context the deep consequences of every Borel seed
form a universally measurable set,'' and the same is true with ``Borel
seed'' replaced by ``$G_\delta$ seed in a compact space of observations.''
\end{theorem}
\begin{proof}
(a) By Theorem~\ref{thm:bounds}(iii), Theorem~\ref{thm:fsigma}, and
Corollary~\ref{cor:tame}, since coanalytic sets are universally measurable
and have the Baire property \cite[\S21, \S29]{kechris}.

(b) If $V=L$ there is a $\BD^1_2$ subset $S$ of the Cantor space that is
not measurable for the coin-tossing measure $\lambda$, and another that
lacks the Baire property \cite[Ch.~25]{jech}. Apply
Theorem~\ref{thm:sharp}(iii) with $X_0=2^{\N}$ and $P=2^{\N}\setminus S$,
and let $\mu$ be $\lambda$ on the clopen summand $X_0$. Then
$D_1(A)=P$ is not $\mu$-measurable.

(c) Let $\mu$ be a Borel probability measure on $X$. By
Theorem~\ref{thm:bounds}(ii) it suffices to show that $\BS^1_2$ subsets of
$X$ are $\mu$-measurable. The atomic part of $\mu$ measures every set. If
the continuous part $\mu_c$ is nonzero, the measure isomorphism theorem
\cite[17.41]{kechris} gives a Borel isomorphism of $X$ onto $[0,1]$
carrying the normalized $\mu_c$ to Lebesgue measure, and Borel isomorphisms
preserve $\BS^1_2$.

The hypothesis of (c) follows from Martin's axiom for $\aleph_1$ dense
sets, which is consistent relative to ZFC \cite{martinSolovay},
\cite[Ch.~26]{jech}, and from the existence of a measurable cardinal
\cite[\S14]{kanamori}; $V=L$ is consistent relative to ZFC.
\end{proof}

The distinction is not that a particular data set changes its
measurability as the model of set theory changes. Rather, the universal
assertion that \emph{all} such consequence sets are measurable cannot be
decided from ZFC alone. Within the classes covered by
Theorem~\ref{thm:fsigma}, measurability is guaranteed. In contrast, the
$G_\delta$ constructions of Theorem~\ref{thm:sharp} are expressive enough
to exhibit the independence phenomenon in
Theorem~\ref{thm:measurable}.

\subsection{Carriers}

An extent $C$ records what \emph{all} the currents compatible with it
have in common. It need not coincide with the complete set of
observations satisfied by any one of these currents. This distinction
motivates the notion of a \emph{carrier}. For an extent $C$ of a context,
a current $y\in Y$ is a carrier if its entire collection of compatible
observations is $I^y=C$; write $\Car(C)$ for the set of carriers.

\begin{theorem}[Recognizing carriers]\label{thm:driver}
For a Borel extent $C$ of a Borel context, $\Car(C)$ is coanalytic. There
is a closed Borel context with a clopen extent $C$ for which $\Car(C)$ is
$\BP^1_1$-complete.
\end{theorem}
\begin{proof}
The condition $\forall x\,[x\in C\leftrightarrow(x,y)\in I]$ is coanalytic.
For sharpness let $X=\Baire\sqcup\{\bot\}$, $Y=\Tr$, and $x\,I\,S$ iff
$x\in[S]$, a closed relation. Let $C=\{x:x(0)=0\}$, and send a tree $S$ to
the tree $\varphi(S)$ consisting of the empty sequence, all sequences
beginning with $0$, and all $\langle1\rangle^\frown u$ with $u\in S$. The
map $\varphi$ is continuous, and $[\varphi(S)]=C$ iff $S\in\WF$. In
particular $C=I^y$ for some current $y$, so $C$ is an extent.
\end{proof}

In homogeneous linear contexts with $\dim N<\infty$ and countably many
tokens, every consistent extent has a carrier
(Proposition~\ref{prop:zero}). Countability cannot be dropped: with one
token for each line through the origin of $N=\R^2$, the consistent extent
$c(\varnothing)=\varnothing$ has no carrier.

\section{What is invariant}\label{sec:category}

\subsection{Morphisms and the transport of consequence}

\begin{definition}\label{def:chu}
A \emph{morphism of contexts} $(f,g):(X,Y,I)\to(X',Y',I')$ is a pair of
maps $f:X\to X'$, $g:Y'\to Y$ with
\[
 x\,I\,g(y')\iff f(x)\,I'\,y'\qquad(x\in X,\ y'\in Y').
\]
Composition is $(f',g')\circ(f,g)=(f'f,gg')$, and $\Ctx$ is the resulting
category. For nonempty $Z\subseteq Y$ let $K|_Z=(X,Z,I\cap(X\times Z))$,
with closure $c^Z(A)=\{x:A\up\cap Z\subseteq I_x\}$. Then $c\leq c^Z$, and
$Z$ is \emph{dense} in $K$ if $c^Z=c$.
\end{definition}

These are the usual Chu-space morphisms for a two-element value set
\cite{barr,pratt}. The two maps have opposite directions for a reason:
$f$ translates an old observation into the new context, while $g$
interprets a new current as an old one. The equivalence in
Definition~\ref{def:chu} requires the translation to preserve the answer
to every compatibility test. In particular, $f(\bot)$ has an empty test
set, as a contradiction marker should. The following transport identity
shows exactly what this condition means for consequence.

\begin{lemma}[Transport]\label{lem:transport}
For a morphism $(f,g):K\to K'$ and $A\subseteq X$,
\[
 (f[A])^{\uparrow'}=g^{-1}[A\up],\qquad
 f^{-1}\bigl[c'(f[A])\bigr]=c^{\,g[Y']}(A).
\]
\end{lemma}
\begin{proof}
A current $y'$ satisfies the translated evidence $f[A]$ precisely
when $f(a)\,I'\,y'$ for every $a\in A$. By the defining equivalence
for a morphism this says $a\,I\,g(y')$ for every $a\in A$, proving
the first identity.

To prove the second, look for a counterexample to $f(x)$ among these
currents. Its image under $g$ must satisfy $A$ and refute $x$. Conversely,
any $w\in A\up\cap g[Y']$ refuting $x$ has a preimage $y'$ under $g$,
and that preimage satisfies $f[A]$ and refutes $f(x)$. Thus the old
and translated implications have exactly the same test for failure
once the old currents are restricted to $g[Y']$.
\end{proof}

For example, take the morphism from the four surface currents of the
two lights to the context restricted to $(0,0)$ and $(1,1)$. Its
observation map is the identity and its current map is the inclusion
of the two currents into the four. Its image omits $(1,0)$, the only
counterexample to the implication from $p$ to $q$. By contrast, giving
two names to $(1,1)$ while retaining all four currents makes the current
map surjective. Every old counterexample then has a preimage.

\begin{corollary}\label{cor:transport}
Let $(f,g):K\to K'$ be a morphism.
\begin{enumerate}[label=(\roman*)]
 \item $f[c(A)]\subseteq c'(f[A])$ for all $A$.
 \item $f^{-1}$ maps extents of $K'$ to extents of $K$ and preserves
 intersections; its left adjoint is $C\mapsto c'(f[C])$.
 \item $f^{-1}\circ c'\circ f=c$ iff $g[Y']$ is dense in $K$, and then $A$
 is feasible iff $f[A]$ is. This holds in particular if $g$ is surjective.
 \item In a filtered context, $(\id_X,Y_t\hookrightarrow Y_s)$ is a
 morphism $K_s\to K_t$ for $s\leq t$, and it transports $c_s$ to $c_t$.
\end{enumerate}
\end{corollary}
\begin{proof}
(i) and (iii) follow from the lemma and $c\leq c^Z$; for feasibility note
that $A$ is infeasible iff $\bot\in c(A)$ and $f[A]$ is infeasible iff
$f(\bot)\in c'(f[A])$. (ii) If $D'$ is an extent of $K'$, then
$c(f^{-1}D')\subseteq f^{-1}[c'(f[f^{-1}D'])]\subseteq f^{-1}[D']$ by (i);
and $c'(f[C])\subseteq D'$ iff $C\subseteq f^{-1}[D']$. (iv) is immediate.
\end{proof}

\subsection{The factorization system}

\begin{definition}\label{def:refcons}
A morphism $(f,g):K\to K'$ is a \emph{refinement} if $f$ is a bijection
and $g$ is injective, a \emph{cover} if $g$ is surjective, and
\emph{conservative} if $g[Y']$ is dense in $K$, that is, if
$f^{-1}\circ c'\circ f=c$. For filtered contexts over the same scale,
$(f,g)$ is \emph{filtered} if $g[Y'_t]\subseteq Y_t$ for all $t$, a
\emph{level-wise cover} if $g[Y'_t]=Y_t$ for all $t$, and
\emph{conservative at $t$} if $g[Y'_t]$ is dense in $K_t$.
\end{definition}

The distinction between these classes is semantic. A
\emph{refinement} keeps the observation labels, up to bijection, but may
remove currents and thereby create new consequences. A \emph{cover}
retains access to every old current through the backward map, so it does
not alter consequence as tested from the old observations. Covers include
surjective reparameterizations and identifications of currents that no
observation can distinguish. A morphism is \emph{conservative} when the
visible currents suffice to reproduce the original closure; surjectivity
is sufficient but not necessary. Filtered morphisms impose these
conditions separately at each depth.

\begin{theorem}[Refinements and covers]\label{thm:factor}
\leavevmode
\begin{enumerate}[label=(\roman*)]
 \item Every morphism $(f,g):K\to K'$ factors as
 \[
 \begin{tikzcd}[column sep=large]
 K\arrow[r,"{(\id_X,\,\iota)}"] &
 K|_{g[Y']}\arrow[r,"{(f,\,\bar g)}"] & K',
 \end{tikzcd}
 \]
 a refinement followed by a cover, where $\iota$ is the inclusion of
 $g[Y']$ in $Y$ and $\bar g$ the corestriction of $g$. The morphism is
 conservative iff its refinement part is.
 \item Refinements are orthogonal to covers: for every commutative square
 \[
 \begin{tikzcd}
 K\arrow[r,"u"]\arrow[d,"e"'] & K_2\arrow[d,"m"]\\
 K_1\arrow[r,"v"']\arrow[ur,dashed,"d"] & K_3
 \end{tikzcd}
 \]
 with $e$ a refinement and $m$ a cover there is a unique morphism $d$ with
 $de=u$ and $md=v$.
 \item Hence refinements and covers form an orthogonal factorization
 system on $\Ctx$, and the factorization in \textup{(i)} is unique up to a
 unique isomorphism.
 \item The same holds for filtered contexts and filtered morphisms, with
 filtered refinements and level-wise covers; the middle context of a
 filtered morphism has the levels $g[Y'_t]$.
\end{enumerate}
\end{theorem}
\begin{proof}
(i) Put $J=g[Y']$. The intermediate context has the old observations
and just the currents in $J$, with the old satisfaction relation restricted
to them. The first arrow fixes each observation and includes $J$ in $Y$,
so it is a refinement. For the second arrow, view $g$ as a surjection
$\bar g:Y'\to J$. For $y'\in Y'$ the observation $x$ holds at $\bar g(y')$
precisely when $f(x)$ holds at $y'$, by the original morphism condition.
This gives a cover. The composite has observation map $f$ and current
map $\iota\bar g=g$. Both the composite and its refinement are
conservative exactly when $J$ is dense in $K$.

(ii) Write $e=(f_e,g_e)$, $m=(f_m,g_m)$, $u=(f_u,g_u)$, $v=(f_v,g_v)$, with
$g_e:Y_1\to Y$ injective, $f_e:X\to X_1$ bijective, and $g_m:Y_3\to Y_2$
surjective. Commutativity means $f_mf_u=f_vf_e$ and $g_ug_m=g_eg_v$. A
diagonal $d=(f_d,g_d)$ must satisfy $f_df_e=f_u$ and $g_dg_m=g_v$, which
forces $f_d=f_uf_e^{-1}$ and $g_d(g_m(y_3))=g_v(y_3)$. The latter is well
defined: if $g_m(y_3)=g_m(y_3')$ then
$g_eg_v(y_3)=g_ug_m(y_3)=g_ug_m(y_3')=g_eg_v(y_3')$, and $g_e$ is
injective. The remaining equations $f_mf_d=f_v$ and $g_eg_d=g_u$ follow
from commutativity. Finally $d$ is a morphism: for $x\in X$ and
$y_3\in Y_3$,
\[
 f_e(x)\,I_1\,g_v(y_3)\iff x\,I\,g_eg_v(y_3)\iff x\,I\,g_ug_m(y_3)
 \iff f_u(x)\,I_2\,g_m(y_3),
\]
using that $e$ and $u$ are morphisms, and every element of $X_1$ and of
$Y_2$ has the form $f_e(x)$ and $g_m(y_3)$.

(iii) Both classes contain the isomorphisms and are closed under
composition, so (i) and (ii) give an orthogonal factorization system
\cite[\S5.5]{borceux}; uniqueness of factorizations is a general property
of such systems.

(iv) Give $K|_{g[Y']}$ the levels $g[Y'_t]$. They are nonempty and
decreasing, the largest is $g[Y']$, the inclusion $\iota$ is filtered
because $g$ is, and $\bar g$ is a level-wise cover. In (ii), if all
morphisms are filtered and $m$ is a level-wise cover, then for
$y_2\in(Y_2)_t$ we may choose $y_3\in(Y_3)_t$ with $g_m(y_3)=y_2$, and
$g_d(y_2)=g_v(y_3)\in(Y_1)_t$. So $d$ is filtered.
\end{proof}

The factorization first restricts the old currents to the image of the
backward map and then translates the resulting context onto the new one.
The first step is where additional consequences can arise. The second is
a cover and preserves consequence as seen from the old observations. The
orthogonality statement adds a uniqueness property to this decomposition:
compatible squares have one and only one diagonal filling morphism.

Let $\Cls$ be the category of explanatory closure structures, with
morphisms the maps $f$ such that $f[c(A)]\subseteq c'(f[A])$ for all $A$
and $c'(\{f(\bot)\})=X'$.

\begin{proposition}[Canonical contexts are free]\label{prop:cls}
Sending a context to its closure and $(f,g)$ to $f$ is a functor
$U:\Ctx\to\Cls$. It has a fully faithful left adjoint $\kappa$, which sends
$(X,\bot,c)$ to its canonical context $K_c=(X,W,\in)$ and $f$ to
$(f,f^{-1}[\,\cdot\,])$. The counit $\kappa UK\to K$ is
$(\id_X,\ y\mapsto I^y)$, and it is conservative.
\end{proposition}
\begin{proof}
$U$ is well defined by Corollary~\ref{cor:transport}(i). Let $f$ be a
morphism of $\Cls$ from $(X,\bot,c)$ to the closure $c'$ of a context
$K'=(X',Y',I')$. For $y'\in Y'$ the set $I'^{y'}=\{y'\}\dn$ is a consistent
extent of $K'$. Its preimage is closed for $c$, as in the proof of
Corollary~\ref{cor:transport}(ii), and omits $\bot$ because
$f(\bot)\in I'^{y'}$ would give $I'^{y'}\supseteq c'(\{f(\bot)\})=X'$. So
$g(y')=f^{-1}[I'^{y'}]$ defines a morphism $(f,g):K_c\to K'$, and the
morphism condition forces this $g$. Hence
$\Ctx(K_c,K')\cong\Cls((X,\bot,c),UK')$ naturally. Since $U\kappa=\id$ by
Theorem~\ref{thm:representation}, the unit is the identity and $\kappa$ is
fully faithful. The counit corresponds to the identity of $UK$; it is
conservative because $U$ sends it to an identity.
\end{proof}

The adjunction makes precise the relation between the semantic and
syntactic descriptions. The functor $U$ keeps the observations and their
closure, forgetting the particular currents chosen to represent them.
The canonical context $K_c$ supplies one such representation using all
proper closed sets. Its universal property says that a map preserving
consequence determines a unique context morphism out of $K_c$ once the
target currents are given. In categorical terms the closure structures
form a full coreflective subcategory of contexts. The corresponding
interpretation applies level by level to the filtered setting.

\subsection{Invariance of depth certificates}

\begin{theorem}[Invariance]\label{thm:invariance}
Let $(f,g):K\to K'$ be a filtered morphism and $r\neq0$.
\begin{enumerate}[label=(\roman*)]
 \item For all $A$ and $t$, $f[c_t(A)]\subseteq c'_t(f[A])$: consequences
 are preserved and non-consequences are reflected.
 \item If $(f,g)$ is conservative at $0$ and at $r$, then for all
 $A\subseteq X$, $A$ is feasible at $r$ iff $f[A]$ is, and then
 \[
 f^{-1}\bigl[D'_r(f[A])\bigr]=D_r(A),\qquad
 f^{-1}\bigl[c'_r(f[A])\bigr]=c_r(A).
 \]
 Thus $(A,e,r)$ is a depth certificate in $K$ iff $(f[A],f(e),r)$ is one
 in $K'$, and a deep current set of $K$ is the preimage of one of $K'$.
 \item If $(f,g)$ is conservative at every level, then
 $\tv{f[A]}{f(x)}'=\tv Ax$ for all $A$ and $x$: the truth values of
 Section~\ref{sec:truth} are invariant.
\end{enumerate}
\end{theorem}
\begin{proof}
(i) is Corollary~\ref{cor:transport}(i) at level $t$. (ii) By
Corollary~\ref{cor:transport}(iii) at the levels $0$ and $r$ we have
$f^{-1}\circ c'_t\circ f=c_t$ for $t\in\{0,r\}$ and the statement on
feasibility. Applying this to $A$ and to $\varnothing$ gives
$f^{-1}[c'_0(f[A])\cup B'_r]=c_0(A)\cup B_r$. (iii) is the same identity at
every level.
\end{proof}

The invariance theorem has two different strengths. Any filtered
morphism preserves positive consequences, but it may introduce new ones.
If it is conservative at both levels relevant to a certificate, it also
reflects the surface and depth-$r$ exclusions in the definition of
$D_r(A)$; this gives the stated equivalence of certificates. Conservativity
at every level preserves their entire upward closed truth values. Thus
a change of parameterization does not change certified depth when the
old consequences can still be recovered from the new currents. By
contrast, the filtration itself matters: changing which currents are
admissible at which depths can change the certificates.

\begin{remark}[Borel morphisms]\label{rem:borelmor}
If $K,K'$ are Borel contexts and $f,g$ are Borel maps, the image $g[Y']$ is
analytic and need not be Borel, so the middle context of
Theorem~\ref{thm:factor} has an analytic set of currents. The bounds on
closures in Theorem~\ref{thm:bounds} survive: for analytic $Z\subseteq Y$,
$x\in c^Z(A)$ iff $\forall y\,[y\notin Z\text{ or }y\notin A\up\text{ or }
(x,y)\in I]$, which is coanalytic for countable $A$ and $\BP^1_2$ for
analytic $A$. Thus the factorization of Theorem~\ref{thm:factor}(i)
exists for Borel contexts once analytic sets of currents are allowed.
Whether the diagonals of Theorem~\ref{thm:factor}(ii) are Borel in this
setting is not addressed here.
\end{remark}

\section{Linear depth structures}\label{sec:linear}

The abstract semantics becomes concrete when a current is a vector of
flows, for instance one value on each branch of a network, and each
observation specifies the value of a linear functional of it. The flow
reading of Section~\ref{sec:axioms} is then literal: currents can be
superposed, and imposing additional laws, typically conservation laws,
restricts the affine space of admissible vectors. The Galois closure can then be analyzed using
linear algebra: at finite dimension through ordinary spans, and with
continuous tests in infinite dimension through weak$^*$-closed spans.

\subsection{Linear contexts}

\begin{definition}\label{def:linear}
A \emph{linear context} consists of a real vector space $V$, a set $E$ of
tokens, for each $e\in E$ a linear functional $\varphi_e:V\to\R$ and a
value $y_e\in\R$, and a nonempty affine subspace $Y\subseteq V$ with
direction space $N$. Its context has currents $Y$ and
\[
 e\,I\,z\iff\varphi_e(z)=y_e .
\]
It is \emph{homogeneous} if $Y=N$ and all $y_e=0$. For $A\subseteq E$ put
$N_A=N\cap\bigcap_{a\in A}\ker\varphi_a$. Fix $z_*\in Y$ and define linear
functionals on $N\times\R$ by
\[
 p_e(x,s)=\varphi_e(x)-s\,\bigl(y_e-\varphi_e(z_*)\bigr),\qquad
 p_\bot(x,s)=s,
\]
and $P_A=\{p_a:a\in A\}$.
\end{definition}

The coordinates $(x,s)$ combine the direction $x$ of an affine space
with an extra scalar $s$. Setting $s=1$ recovers the original affine
equation: $z=z_*+x$ satisfies observation $e$ exactly when
$p_e(x,1)=0$. The extra functional $p_\bot(x,s)=s$ encodes the
impossible requirement $s=0$ alongside the normalization $s=1$.
Homogenization permits the same span criterion to express both logical
consequence and inconsistency.

\begin{proposition}\label{prop:lin-closure}
Let $A$ be feasible with $z_0\in A\up$. Then $A\up=z_0+N_A$, and for
$e\in E$,
\[
 e\in c(A)\iff\varphi_e(z_0)=y_e\ \text{and}\ N_A\subseteq\ker\varphi_e .
\]
\end{proposition}
\begin{proof}
Two currents compatible with $A$ differ by an element of $N_A$, and
conversely. Then $e\in c(A)$ iff $\varphi_e(z_0+n)=y_e$ for all
$n\in N_A$.
\end{proof}

\begin{theorem}[Finitely many degrees of freedom]\label{thm:lin-finite}
Let $K$ be a linear context with $\dim N=q<\infty$.
\begin{enumerate}[label=(\roman*)]
 \item $K$ is Noetherian of dimension at most $q$. Hence every feasible
 extent has a seed of at most $q$ tokens, and every infeasible set has an
 infeasible subset of at most $q+1$ tokens.
 \item $A$ is feasible iff $p_\bot\notin\Span P_A$.
 \item If $A$ is feasible, $c(A)\cap E=\{e:p_e\in\Span P_A\}$.
\end{enumerate}
Thus the consistent extents are the flats, not containing $\bot$, of the
linear matroid on the vectors $p_x$, $x\in E\cup\{\bot\}$.
\end{theorem}
\begin{proof}
(i) Intents are affine subspaces of $Y$, and a strictly decreasing chain of
nonempty affine subspaces of a $q$-dimensional affine space has at most
$q+1$ members. Apply Theorem~\ref{thm:noeth}. (ii) and (iii) are the case
of Theorem~\ref{thm:lin-weak} below in which $N$ has its unique Hausdorff
vector topology: every linear functional is continuous and every subspace
of the dual of $N\times\R$ is weak$^*$-closed.
\end{proof}

The theorem separates consistency from consequence in homogeneous
coordinates. Consistency means that the impossible equation is not in
the span generated by the evidence; once consistency is established,
consequences are precisely the equations lying in that span. Thus a
consistent extent is a flat of the associated pointed linear matroid,
with the distinguished point $\bot$ excluded \cite{oxley}. The stated
bounds on seed size reflect the number of independent directions that
the evidence can eliminate.

\subsection{Continuous tests in infinite dimension}

Without a bound on the dimension, spans must be closed. Let $N$ carry a
locally convex Hausdorff topology in which every $\varphi_e|_N$ is
continuous; then the $p_x$ are continuous linear functionals on
$N\times\R$. For a set $P$ of such functionals let $\wspan P$ be the
closure of its linear span in the weak$^*$ topology of the dual of
$N\times\R$.

\begin{theorem}[Extents are weak$^*$-closed flats]\label{thm:lin-weak}
In a linear context with continuous tests:
\begin{enumerate}[label=(\roman*)]
 \item $A$ is feasible iff $p_\bot\notin\wspan P_A$;
 \item if $A$ is feasible, $c(A)\cap E=\{e:p_e\in\wspan P_A\}$;
 \item $c$ is finitary iff, for every $A\subseteq E$ and every $x\in X$
 such that $A$ is feasible or $x=\bot$,
 \[
 p_x\in\wspan P_A\ \Longrightarrow\ p_x\in\Span P_A .
 \]
 This holds in particular when the functionals $\varphi_e|_N$ span a
 finite-dimensional space.
\end{enumerate}
\end{theorem}
\begin{proof}
The extra coordinate in $N\times\R$ lets us treat affine equations as
homogeneous ones. An actual solution is represented by a vector $(x,1)$.
More generally, any solution of the homogeneous equations with nonzero
last coordinate can be rescaled to have last coordinate $1$.

Let $S=\bigcap_{a\in A}\ker p_a$, a closed subspace of $N\times\R$. By the
bipolar theorem \cite[Ch.~IV]{schaefer}, the continuous functionals
vanishing on $S$ are exactly the members of $\wspan P_A$. (i) $A$ is
feasible iff $S$ contains a point $(x,1)$, iff the subspace $S$ is not
contained in $\ker p_\bot$. (ii) If $(x_0,1)\in S$ then
$S=\{(sx_0+n,s):n\in N_A,\ s\in\R\}$ is the linear span of the points
$(x,1)$ with $z_*+x\in A\up$. So $e\in c(A)$ iff $p_e$ vanishes on these
points iff $p_e$ vanishes on $S$. (iii) Finite-dimensional subspaces are
weak$^*$-closed, so for finite $F$ the closure in (i) and (ii) can be
omitted. If the condition holds and $x\in c(A)$, then either $A$ is
feasible and $p_x\in\Span P_F$ for a finite $F\subseteq A$, whence
$x\in c(F)$; or $A$ is infeasible, $p_\bot\in\Span P_F$ for a finite
$F\subseteq A$, and $c(F)=X$. Conversely, if $c$ is finitary and
$p_x\in\wspan P_A$ with $A$ feasible or $x=\bot$, then $x\in c(A)$ by (i)
and (ii), so $x\in c(F)$ for a finite $F\subseteq A$. If $F$ is feasible,
$p_x\in\Span P_F$ by (ii). If not, then $x=\bot$, because $A$ would
otherwise be feasible, and $p_\bot\in\Span P_F$ by (i). For the last
assertion, if the $\varphi_e|_N$ span a finite-dimensional space, so do
the $p_x$, and all spans are closed.
\end{proof}

The distinction from the finite-dimensional case is topological.
Infinite evidence can entail an equation that lies only in the
weak$^*$ closure of the span of the original equations. The theorem
specifies exactly when this phenomenon prevents finitariness: an added
test in that closure must already belong to the algebraic span if it is
to have a finite witness. Example~\ref{ex:entire} illustrates the gap
between closed span and algebraic span using evaluations of entire
functions.

\subsection{Laws and the anatomy of a deep consequence}

\begin{definition}\label{def:lindepth}
A \emph{linear depth structure} is a linear context with a decreasing
family of nonempty affine subspaces $Y_t\subseteq Y$, $t\in T$, $Y_0=Y$,
with direction spaces $N_t$. A linear map $\Lambda:V\to U$ is a \emph{law
from depth $0$ to depth $r$} if $N_r=N_0\cap\ker\Lambda$.
\end{definition}

Such a law always exists, for instance the quotient map $N_0\to N_0/N_r$
extended to $V$. In applications it is given: $Y_r$ is the set of currents
in $Y_0$ satisfying additional equations $\Lambda z=u$.

\begin{theorem}[Deep consequences factor through the laws]\label{thm:lin-deep}
Let $\Lambda$ be a law from depth $0$ to depth $r$ in a linear depth
structure, let $A$ be feasible at $r$ with $z_0\in A\upa r$, and let
$N^0_A=N_0\cap\bigcap_{a\in A}\ker\varphi_a$ be the freedom left by $A$ at
the surface. For $e\in E$ with $\varphi_e(z_0)=y_e$:
\begin{enumerate}[label=(\roman*)]
 \item $e\in c_r(A)$ iff $\varphi_e|_{N^0_A}=\psi\circ\Lambda|_{N^0_A}$
 for some linear functional $\psi$ on $U$;
 \item $e\in c_0(A)$ iff $\varphi_e|_{N^0_A}=0$;
 \item $e\in B_r$ iff $\varphi_e|_{N_r}=0$.
\end{enumerate}
Hence $e\in D_r(A)$ iff $\varphi_e$ is a nonzero functional of the law
values on $N^0_A$ and does not vanish on $N_r$.
\end{theorem}
\begin{proof}
The point $z_0$ satisfies the evidence, the deeper law, and the proposed
equation $e$. It therefore suffices to test variations about $z_0$.
The surface solutions of $A$ have the form $z_0+h$ with $h\in N^0_A$.
Imposing the law restricts $h$ to $N^0_A\cap\ker\Lambda$. Since
$\varphi_e(z_0)=y_e$, the equation remains true along a variation $h$
exactly when $\varphi_e(h)=0$.

For (i), any functional of the form $\psi\circ\Lambda$ vanishes on
$\ker\Lambda$. Conversely, suppose $\varphi_e$ vanishes on
$N^0_A\cap\ker\Lambda$. On $\Lambda[N^0_A]$ define
$\psi(\Lambda h)=\varphi_e(h)$. This is well defined because two
vectors in $N^0_A$ with the same law value differ by a vector in that
kernel. The resulting linear functional extends algebraically to $U$.
For (ii) all variations in $N^0_A$ must preserve the equation. For
(iii) the evidence is dropped, so all variations in $N_r$ must
preserve it. These are the two stated vanishing conditions.
\end{proof}

For a concrete instance, let a current be $(u,v)\in\R^2$, the flows on
two branches that merge at a junction. Take $u=1$ as evidence and
impose at depth $r$ the law $\Lambda(u,v)=u+v=3$, which fixes the merged
flow.
The common solution is $(1,2)$. The evidence alone leaves variations
$(0,h)$, along which the proposed observation $v=2$ varies by $h$.
The law also varies by $h$ on those directions, so the factorization
uses $\psi(h)=h$. Along the law alone, however, variations $(h,-h)$
still change $v$. Thus $v=2$ follows from the evidence and the law
together and passes both exclusions required for a deep consequence.

\subsection{Supports}

In a homogeneous linear context a token says that a current vanishes
somewhere. For a current $z\in N$ let
$Z(z)=\{e\in E:\varphi_e(z)=0\}=I^z$ be its \emph{zero set} and
$E\setminus Z(z)$ its \emph{support}.

\begin{proposition}[Extents are zero sets]\label{prop:zero}
In a homogeneous linear context every seed is feasible, every zero set
$Z(z)$ is a consistent extent, and every consistent extent is an
intersection of zero sets. If $\dim N<\infty$ and $E$ is countable, every
consistent extent $C$ has a carrier: $C=Z(z)$ for some $z\in C\up$.
Equivalently, the complements of the consistent extents are exactly the
supports of the admissible currents.
\end{proposition}
\begin{proof}
The zero current is compatible with every token. Sets of the form $I^y$
are extents, and every extent is the intersection of the $I^y$ with
$y\in C\up$. Now let $\dim N<\infty$ and $E$ be countable, and put
$M=C\up$, a subspace. For each token $e\notin C$ the subspace
$M\cap\ker\varphi_e$ is proper. A finite-dimensional real vector space is
not a countable union of proper subspaces, so some $z\in M$ lies in none of
them, and $Z(z)=C$.
\end{proof}

In this homogeneous situation the meaning of a carrier is especially
simple: its zero set is exactly the extent, and its support is the
complement. The final part of Proposition~\ref{prop:zero} ensures that,
under its finite-dimensionality and countability hypotheses, an extent
can be represented by a single current rather than only by an
intersection of zero sets. The descriptive-set-theoretic carrier result
in Theorem~\ref{thm:driver} indicates why this representation should not
be assumed in arbitrary contexts.

\subsection{Two examples}

\begin{example}[A deep current set with no finite certificate]\label{ex:entire}
This example separates logical entailment from finite derivability. The
surface admits two independent entire functions; depth one requires the
second to be the derivative of the first. Infinitely many values with an
accumulation point determine an entire function, but finitely many do not
fix its derivative everywhere.
Let $\OC$ be the space of entire functions with the topology of locally
uniform convergence, a separable Fr\'echet space, and $V=\OC\times\OC$. Let
\[
 E=\{\mathsf A,\mathsf B\}\times\C\times\C,\qquad
 (\mathsf A,w,v)\,I\,(f,g)\iff f(w)=v,\quad
 (\mathsf B,w,v)\,I\,(f,g)\iff g(w)=v .
\]
The tests are complex linear and continuous, and the results of this
section hold verbatim over $\C$. Let $Y_0=V$ and
$Y_1=\{(f,g):g=f'\}$; the law is $\Lambda(f,g)=g-f'$. The surface is the
product of two independent sources, and depth one couples them by
differentiation. This is a closed Borel filtered context, so all extents
are closed.

Fix $f_*\in\OC$ and $A_*=\{(\mathsf A,1/n,f_*(1/n)):n\geq1\}$. By the
identity theorem $A_*\upa0=\{f_*\}\times\OC$ and
$A_*\upa1=\{(f_*,f_*')\}$, so
\[
 c_0(A_*)=\{(\mathsf A,w,f_*(w)):w\in\C\},\qquad
 D_1(A_*)=\{(\mathsf B,w,f_*'(w)):w\in\C\},
\]
since $B_1=\varnothing$. The deep current set $c_1(A_*)$ is the union of
the graphs of $f_*$ and $f_*'$ in the two sources, in accordance with
Corollary~\ref{cor:cross}. No finite $F\subseteq A_*$ certifies any of its
witnesses: for $w_0,v\in\C$, Hermite interpolation gives a polynomial $f$
agreeing with $f_*$ on the finitely many points of $F$ with $f'(w_0)=v$.
Hence, by Corollary~\ref{cor:finitecert}, the level $K_1$ is not
Noetherian, and the complement of the test of a witness is not compact in
any topology on $Y_1$ that makes the tests of $A_*$ closed.
\end{example}

\begin{example}[Conservation laws on a complex]\label{ex:complex}
Here the currents are coefficient vectors on the cells of a chain
complex. The successive restrictions first enforce conservation and then
additional orthogonality conditions. They illustrate how the partial
order of depth can record the independent imposition of different
constraints.
Let
$C_{k+1}\xrightarrow{\ \partial'\ }C_k\xrightarrow{\ \partial\ }C_{k-1}$
be linear maps of finite-dimensional real inner product spaces with
$\partial\partial'=0$, and let $E$ be an orthogonal basis of $C_k$, the
\emph{cells}; the token $e$ asserts that the coefficient of a current
$z\in C_k$ on the cell $e$ vanishes. Put $Z=\ker\partial$, and for a subspace
$F\subseteq C_{k+1}$ let
\[
 \Hc_F=Z\cap\partial'[F]^{\perp}.
\]
Then $Z=\partial'[F]\oplus\Hc_F$ orthogonally, so
$\Hc_F\cong Z/\partial'[F]$; and $F\subseteq F'$ implies
$\Hc_{F'}\subseteq\Hc_F$, with orthogonal projections satisfying
$P_{F'}P_F=P_{F'}$. A family of subspaces $F_t$ increasing with $t$
therefore gives a linear depth structure with levels
\[
 C_k\ \supseteq\ Z\ \supseteq\ \Hc_{F_t}\qquad(t\in T),
\]
whose laws are conservation, $\partial z=0$, and the vanishing of
$\langle z,\partial'\sigma\rangle$ for $\sigma\in F_t$. Here the scale is
naturally a partial order: the subspaces $F$ spanned by sets of
$(k+1)$-cells form a lattice, and laws can be imposed on some cells
independently of others. At the level $C_k$ the closure is the identity on
sets of cells: ordinary sets. At the level $\Hc_{F}$ the space of currents has
dimension $\dim Z/\partial'[F]$, which for $F=C_{k+1}$ is a Betti number;
by Theorem~\ref{thm:lin-finite} it bounds the size of the seeds of deep
current sets. For $k=0$ on a graph with orthonormal vertices, $\Hc$ consists of the
functions constant on connected components and the extents are the unions
of components; for $k=1$ the level $Z$ consists of the conserved flows,
whose matroid is the bond matroid of the graph. 
\end{example}

\section*{Declaration of AI use:} This manuscript was discussed and edited with assistance from Anthropic Claude Fable 5.2 and OpenAI ChatGPT (GPT-6.2). All analytical claims and interpretations are the responsibility of the author.

\end{document}